\documentclass[11pt,a4paper,reqno]{amsart}
\usepackage[T1]{fontenc}
\usepackage[utf8]{inputenc}
\usepackage{lmodern,amsmath,amssymb,mathtools}
\usepackage[expansion=false]{microtype}
\usepackage[margin=29mm,top=27mm,bottom=29mm,headheight=14pt,headsep=12pt]{geometry}
\usepackage{xcolor}
\definecolor{ink}{RGB}{17,53,86}
\usepackage[colorlinks=true,linkcolor=ink,citecolor=ink,urlcolor=ink,
  bookmarksnumbered=true,bookmarksdepth=2]{hyperref}
\hypersetup{pdftitle={A Liouville theorem for the Lane-Emden system on the Heisenberg group under Hopf circle symmetry},
 pdfauthor={Jialin Wang, Shuijin Zhang},pdfsubject={Subcritical hyperbola and central pressure}}
\allowdisplaybreaks[2]
\numberwithin{equation}{section}
\newtheorem{theorem}{Theorem}[section]
\newtheorem{lemma}[theorem]{Lemma}
\newtheorem{proposition}[theorem]{Proposition}
\newtheorem{corollary}[theorem]{Corollary}
\theoremstyle{remark}
\newtheorem{remark}[theorem]{Remark}
\newcommand{\HH}{\mathbb H^n}
\newcommand{\R}{\mathbb R}
\newcommand{\C}{\mathbb C}
\newcommand{\LH}{\Delta_H}
\newcommand{\NH}{\nabla_H}
\newcommand{\e}{\varepsilon}
\newcommand{\p}{\partial}
\newcommand{\dd}{\,\mathrm d}
\newcommand{\diff}{\mathrm d}
\newcommand{\ind}{\mathbf 1}
\newcommand{\rot}{\mathcal R}
\newcommand{\ax}{\mathcal S}
\newcommand{\XX}{\mathcal X}
\newcommand{\EE}{\mathbb E}
\newcommand{\law}{\mathbb P}
\newcommand{\mom}{\mathcal M}
\newcommand{\pot}{\mathcal V}
\newcommand{\mass}{\mathcal I}
\newcommand{\press}{\mathcal P}
\newcommand{\dvol}{\dd z\dd w\dd\tau}
\newcommand{\intz}{\int_{\R^m}}
\newcommand{\tr}{\mathsf{T}}
\newcommand{\Step}[1]{\par\smallskip\noindent\textit{#1.}\enspace\ignorespaces}
\newcommand{\arx}[1]{\href{https://arxiv.org/abs/#1}{arXiv:#1}}
\newcommand{\doi}[2]{\href{https://doi.org/#1}{#2}}
\DeclareMathOperator{\diam}{diam}
\DeclareMathOperator{\supp}{supp}
\title[Hopf symmetry and the Lane--Emden system]{A Liouville theorem for the Lane--Emden system\\
on the Heisenberg group under Hopf circle symmetry}
\makeatletter
\renewcommand{\@setauthors}{%
  \par\nobreak\vspace{12pt}%
  {\centering\normalfont\normalsize\authors\par}%
  \nobreak\vspace{6pt}}
\makeatother
	\author[S.\ Zhang, J.\ Chen, J.\ Wang, T.\ Zhong]{\large $\mathrm{Shuijin~Zhang}$$^{\ast}$,~$\mathrm{Jianbin~Chen}$,~$\mathrm{Jialin~Wang}$,~$\mathrm{Tao~Zhong}$}
\address{Department of Mathematics,
	Gannan Normal University,
	Ganzhou, Jiangxi 341000,
	People's Republic of China}

\email{zhangshuijin@gnnu.edu.cn (S. Zhang)}
\email{1260701013@gnnu.edu.cn (J. Chen)}
\email{wangjialin@gnnu.edu.cn (J. Wang)}
\email{1260701004@gnnu.edu.cn (T. Zhong)}

\thanks{\textsuperscript{*}Corresponding author:
	Shuijin Zhang
	(\texttt{zhangshuijin@gnnu.edu.cn})}

 
\begin{document}
\begin{abstract}
We study the Lane--Emden system $-\LH u=v^p$, $-\LH v=u^q$ on the
Heisenberg group $\HH$, where $n\ge1$, $p,q>0$ and $Q=2n+2$.
By averaging the fundamental solution along Hopf circles and comparing
superlevel intervals on central lines, we exclude positive continuous
weak solutions on $\HH$ for which at least one component is invariant
under all rotations $z\mapsto e^{i\theta}z$, provided that
\[
 \frac{1}{p+1}+\frac{1}{q+1}>\frac{Q-2}{Q}.
\]
A horizontal dilation identity for a translation-invariant probability
measure and a conserved quantity on horizontal slices remove the need
for boundedness, decay or finite energy. For $n\ge2$ the symmetry
assumption is strictly weaker than cylindrical symmetry.
\end{abstract}
\maketitle
\markboth{J. Wang and S. Zhang}{Hopf symmetry and the Lane--Emden system}

\section{Introduction}\label{intro}
We consider the Lane--Emden system
\begin{equation}\label{sys}
 \begin{cases}
 -\LH u=v^p &\text{in }\HH,\\
 -\LH v=u^q &\text{in }\HH,\\
 u,v>0 &\text{in }\HH,
 \end{cases}
\end{equation}
where $n\ge1$, $p,q>0$ and $\LH$ is the standard sub-Laplacian.
Write $\xi=(z,t)\in\C^n\times\R$, set $m=2n$ and let $Q=m+2$ be
the homogeneous dimension. We study the strict subcritical region
\begin{equation}\label{sub}
 s:=\frac1{q+1}+\frac1{p+1}>\frac{Q-2}{Q}.
\end{equation}
The issue is whether one can exclude positive entire solutions
throughout this region without imposing any condition at infinity.
We address this question for solutions invariant under a single circle
of unitary rotations.

For $pq>1$, the natural scaling exponents are
\begin{equation}\label{ab}
 \alpha=\frac{2(p+1)}{pq-1},\qquad
 \beta=\frac{2(q+1)}{pq-1}.
\end{equation}
They satisfy $p\beta=\alpha+2$ and $q\alpha=\beta+2$. In particular,
$u^{q+1}$ and $v^{p+1}$ have the same scaling degree. Condition
\eqref{sub} is equivalent to $\alpha+\beta>Q-2$ in this case.
We treat the case $pq\le1$ separately, before introducing the rescaled solutions.

\subsection{The Euclidean problem}
For the Laplacian in $\R^N$, $N\ge3$, the corresponding hyperbola is
\[
 \frac1{p+1}+\frac1{q+1}=\frac{N-2}{N}.
\]
On the diagonal the scalar Liouville theorem of Gidas and Spruck
\cite{gs} identifies the Sobolev exponent. Away from the diagonal,
the two equations have different scaling powers. A basic feature of the
system is that the Pohozaev identity pairs the gradient of one component
with the gradient of the other. Mitidieri \cite{mit93} developed a
Rellich identity for this type of coupling. The radial existence theorem
of Serrin and Zou \cite{sz98} gives positive solutions on and above
the critical hyperbola.

Moving planes led to nonexistence results for systems with separately
subcritical powers in the work of de Figueiredo and Felmer \cite{df}.
Busca and Man\'asevich \cite{bm} obtained further ranges by using the
scaling exponents in a transformed system. In dimension three,
Serrin and Zou \cite{sz96} proved the conjecture under a polynomial
growth assumption. Pol\'a\v cik, Quittner and Souplet \cite{pqs}
removed this assumption for $p,q>1$ by a doubling and rescaling
argument. Souplet \cite{sou} settled dimension four and proved a
higher-dimensional result under the additional strict inequality
$\max\{\alpha,\beta\}>N-3$ for the superlinear range considered there.

In higher dimensions, Kui Li and Zhitao Zhang \cite{lz} combined
scaling with Sobolev embeddings on spheres. Kui Li, Mingxiang Li and
Juncheng Wei \cite{llw} used an Obata-type inequality and Picone's
identity to cover, for $N\ge5$ and $p,q\ge1$, the region
\[
 \frac1{p+1}+\frac1{q+1}\ge 1-\frac2N+\frac4{N^2}.
\]
In September 2026, OpenAI \cite{oai} proved the subcritical
H\'enon--Lane--Emden conjecture. The unweighted corollary covers all
positive powers in the strict subcritical region. The argument combines
a localized virial identity for the Newtonian interaction with an
inequality on pairs of intervals in the superlevel sets of the sources.
Mitidieri \cite{mit26} subsequently used a Rellich identity and
De Giorgi--Stampacchia truncations along rays. Related nonlocal
developments include the fractional result of Mei and Wei \cite{mw}
and the Hartree system studied by Guo, Niu, Tang and Wang \cite{guo}.
We use the Euclidean nonexistence theorem in dimension $2n$ when
a sequence of rescaled rotation axes escapes to infinity.

\subsection{The scalar equation on the Heisenberg group}
For the scalar equation $-\LH w=w^\ell$, the exponents
\[
 \ell_0=\frac{Q}{Q-2},\qquad \ell_S=\frac{Q+2}{Q-2}
\]
play different roles. Birindelli, Capuzzo Dolcetta and Cutr\`i
\cite{bcc} proved nonexistence for the corresponding supersolution
inequality when $1<\ell\le\ell_0$. Birindelli and Prajapat \cite{bp}
developed a moving plane argument for cylindrical solutions in the
subcritical range. Xu \cite{xu} used vector field methods to extend
the range available without cylindrical symmetry. Ma and Ou
\cite{mo} proved the full subcritical scalar theorem for
$1<\ell<\ell_S$ by generalizing the Jerison--Lee divergence identity
and deriving an integral estimate.

At the critical exponent, the extremals of Jerison and Lee \cite{jl}
give positive solutions. Catino, Li, Monticelli and Roncoroni
\cite{clmr} classified all positive solutions in $\mathbb H^1$ without
a finite-energy hypothesis. Jungang Li
\cite{jli} has given a classification for $n\ge2$ without an assumption
at infinity. In particular, taking the same suitably normalized bubble
in both components of \eqref{sys} shows why strictness in \eqref{sub}
is essential at the diagonal point.

\subsection{The system and the role of symmetry}
For distinct powers, the sum of the two scaling exponents determines
the critical curve. Estimates on a single component can lose the
balance between the two reactions. Pohozaev and V\'eron \cite{pv}
used test functions for systems of inequalities, including the
unweighted range $1<p,q\le Q/(Q-2)$. For $p,q>1$, the unweighted
case of El Hamidi and Kirane \cite[Theorem~2.2]{ek} yields the
criterion $\max\{\alpha,\beta\}\ge Q-2$. This condition can fail
even when $\alpha+\beta>Q-2$.

There is a second difficulty specific to the group. For
$z=(x,y)\in\R^{2n}$, put $J(x,y)=(y,-x)$. The fundamental solution
at a pair of points $(z,t),(w,t')$ contains the factor
\begin{equation}\label{phase}
 \bigl(|z-w|^4+(t-t'-2Jw\cdot z)^2\bigr)^{-n/2}.
\end{equation}
As a function of $t-t'$, this factor is symmetric about a center that
depends on \emph{both} horizontal points. A translation of the two
central coordinates by functions of their own horizontal variables
cannot remove this phase. Indeed, $2Jw\cdot z=A(z)-B(w)$ for every
$z,w$ would force $A$ and $B$ to be constant by setting $z=0$ and
$w=0$ in turn. This dependence matters when the endpoints of an
interval must be integrated against every point of the other source.

Kumar, Ruzhansky and Rong Zhang \cite[Corollary~1.3]{krz}
combined moving planes and integral estimates to exclude positive
cylindrical solutions of \eqref{sys} for $n\ge1$ in the square
\begin{equation}\label{square}
 0<p,q<\ell_S.
\end{equation}
A cylindrical function has the form $U(|z|,t)$. We only require
invariance under the common phase rotation
\begin{equation}\label{hopf}
 \rot_\theta(z,t)=(R_\theta z,t),\qquad R_\theta=\exp(\theta J),
 \qquad\theta\in\R .
\end{equation}
Under the identification $z=x+iy$, this is multiplication by
$e^{-i\theta}$. Its orbits on a horizontal unit sphere are the fibers
of the Hopf map $S^{2n-1}\to\mathbb{CP}^{n-1}$. When $n=1$, the
orbits are the full horizontal circles. When $n\ge2$, a function may
depend on the complex line through $z$. For example, the smooth
function $|z_1|^2/(1+|z|^2)$ is invariant under \eqref{hopf} and
takes different values on the same horizontal sphere.

\subsection{Main results}
We use positive continuous weak solutions, with locally square
integrable horizontal derivatives. Their weak formulation and interior
regularity are given in Section~\ref{prelim}.

\begin{theorem}\label{main}
Let $n\ge1$, $Q=2n+2$ and $p,q>0$ satisfy \eqref{sub}.
There is no positive entire weak solution
\[
 (u,v)\in\bigl(C(\HH)\cap HW^{1,2}_{\rm loc}(\HH)\bigr)^2
\]
of \eqref{sys} for which at least one component is invariant under
$\rot_\theta$ for every $\theta\in\R$. The same assertion holds
for the circle action conjugated by any fixed left translation.
\end{theorem}
\begin{corollary}\label{cyl}
For every $n\ge1$, the system \eqref{sys} has no positive cylindrical
entire solution in the class of Theorem~\ref{main} whenever
\eqref{sub} holds.
\end{corollary}
\begin{proof}
Write $u(z,t)=U(|z|,t)$ and $v(z,t)=V(|z|,t)$. Since
$J^\top=-J$ and $J^2=-I$, the matrix
$R_\theta=(\cos\theta)I+(\sin\theta)J$ satisfies
\[
 R_\theta^\top R_\theta
 =(\cos\theta\,I-\sin\theta\,J)(\cos\theta\,I+\sin\theta\,J)
 =(\cos^2\theta+\sin^2\theta)I=I .
\]
Consequently $|R_\theta z|=|z|$, and
\[
 u(R_\theta z,t)=U(|R_\theta z|,t)=U(|z|,t)=u(z,t),\qquad
 v(R_\theta z,t)=V(|z|,t)=v(z,t).
\]
The hypotheses of Theorem~\ref{main} are therefore satisfied.
\end{proof}

The improvement over \cite[Corollary~1.3]{krz} has two parts.
First, the square \eqref{square} lies strictly inside \eqref{sub}.
Indeed, $2/(1+\ell_S)=(Q-2)/Q$, and each reciprocal in
\eqref{square} is strictly larger than $1/(1+\ell_S)$.
For any $p>\ell_S$, the interval
\[
 \frac1p<q<
 \left(\frac{Q-2}{Q}-\frac1{p+1}\right)^{-1}-1
\]
is nonempty. The upper endpoint is larger than $1/p$ because
$(Q-2)/Q-1/(p+1)<p/(p+1)$. These pairs have $pq>1$ and are outside
the square. For example, in $\mathbb H^2$ the pair $(3,4/3)$ gives
$s=19/28>2/3$ although $\ell_S=2$. Second, for $n\ge2$ the
symmetry class is larger, as the example following \eqref{hopf}
demonstrates. No stability or growth assumption is used.

\subsection{Strategy of the proof}
The proof is organized as one chain of estimates. This order follows the
localized pressure method used in the subcritical Euclidean Lane--Emden
argument, with horizontal dilation and central interval comparison
adapted to the Hopf-invariant Heisenberg setting.

\Step{C0: positivity and potentials}
The weak solution is first upgraded locally and represented by the
positive fundamental solution. The possible nonnegative harmonic
remainder is removed by a global Harnack argument. This step is proved
before any whole-space integral identity is used.

\Step{C1: the product restriction}
Potential lower bounds on Koranyi balls imply \(pq>1\). We introduce the
scaling exponents \(\alpha,\beta\), the common degree
\(d=(q+1)\alpha=(p+1)\beta\), and the subcritical gap
\(\gamma=Qs-(Q-2)>0\).

\Step{C2: uniform reduction and decay}
Doubling selection and the rescaled Hopf action give the transverse bound
\[
 |z|\bigl(u^{1/\alpha}+v^{1/\beta}\bigr)\le C.
\]
The Euclidean Liouville theorem is used only here, to exclude a limit
independent of the central variable. The transverse bound gives uniform
decay of the solution and its first derivatives on all central slices.

\Step{C3: one averaged interaction}
The Hopf average of the fundamental solution produces an even central
kernel \(K\). A stationary probability on the closure of the central
translation orbit allows both nonlinear energies to be written as the
same nonnegative interaction \(\mass\), with pressure \(\press\) defined
using \(P=-\tau\partial_\tau K\).

\Step{C4: the two pressure estimates}
A simultaneous horizontal dilation gives
\[
 \press=n(1-s)\mass .
\]
Comparison of superlevel intervals on two central lines, followed by
endpoint recovery and treatment of whole-line layers, gives
\[
 \press\ge s\mass+(1-s)\mass_{\infty\infty}\ge s\mass .
\]
All layer integrals are first taken as nonnegative quantities. Signed
changes of variables are made only after absolute bounds have been
established.

\Step{C5: the final Hamiltonian contradiction}
The pressure inequalities imply \(\mass=0\). The invariant measure is
therefore concentrated at the zero pair. A conserved slice Hamiltonian
and a monotone slice quantity transfer this information back to the
original bounded solution. Its limits at both ends of the central line
are zero, so it vanishes identically, contradicting strict positivity.
\section{Preliminaries and local estimates}\label{prelim}
\subsection{Group structure and weak solutions}
For $\xi=(z,t)$ and $\eta=(w,t')$, use the conventions
\begin{align}
 \xi\circ\eta&=(z+w,t+t'+2Jz\cdot w),&
 \xi^{-1}&=(-z,-t),\label{law}\\
 \delta_r(z,t)&=(rz,r^2t),&
 \rho(z,t)&=(|z|^4+t^2)^{1/4}.\label{gauge}
\end{align}
The derivative of the map $\eta\mapsto\xi\circ\eta$ in
$(w,t')$ has block matrix
$\left(\begin{smallmatrix} I_m&0\\ 2(Jz)^\top&1\end{smallmatrix}\right)$.
Its determinant is one. Right translation has the same determinant,
since it changes only the bottom left block. Inversion is simultaneous
negation of the coordinates, so it preserves Lebesgue measure as well.
Thus $\dd\xi=\dd z\dd t$ is Haar measure. The identity
$2J(rz)\cdot(rw)=r^2(2Jz\cdot w)$ gives
$\delta_r(\xi\circ\eta)=\delta_r\xi\circ\delta_r\eta$, and
\[
 \det D\delta_r=r^m r^2=r^Q,\qquad
 \rho(\delta_r\xi)^4=|rz|^4+(r^2t)^2=r^4\rho(\xi)^4 .
\]

\Step{Horizontal derivatives and their commutators}
Let $e_i$ be the $i$th coordinate vector in $\R^m$ and put $T=\p_t$.
For a smooth function $\varphi$, set
\[
 H_i\varphi(\xi)
 =\left.\frac{\diff}{\diff s'}\varphi\big(\xi\circ(s'e_i,0)\big)
      \right|_{s'=0}
 =\p_{z_i}\varphi(\xi)+2(Jz)_i T\varphi(\xi).
\]
Associativity gives
\[
H_i\bigl(\xi\mapsto\varphi(\eta\circ\xi)\bigr)
=\bigl(H_i\varphi\bigr)(\eta\circ\xi).
\]
For $z=(x,y)$ we obtain
\[
 X_j=H_j=\p_{x_j}+2y_jT,\qquad
 Y_j=H_{n+j}=\p_{y_j}-2x_jT,\qquad 1\le j\le n.
\]
The coefficient of $T$ is independent of $t$. Thus each $H_i$ has
zero divergence and $\int(H_i\varphi)\psi=-\int\varphi H_i\psi$
for smooth test functions. In the commutator the second derivatives
cancel and the two derivatives of coefficients give
\begin{align*}
 [H_i,H_k]\varphi
 &=2\big(\p_{z_i}(Jz)_k-\p_{z_k}(Jz)_i\big)T\varphi\\
 &=2(J_{ki}-J_{ik})T\varphi=-4J_{ik}T\varphi .
\end{align*}
In particular $[X_j,Y_k]=-4\delta_{jk}T$. The fields and their
first commutators span every tangent space, as required by
H\"ormander's theorem \cite{hor}. Expanding the squares gives
\begin{align*}
 X_j^2\varphi
 &=\p_{x_jx_j}\varphi+4y_j\p_{x_jt}\varphi+4y_j^2\p_{tt}\varphi,\\
 Y_j^2\varphi
 &=\p_{y_jy_j}\varphi-4x_j\p_{y_jt}\varphi+4x_j^2\p_{tt}\varphi .
\end{align*}
Here $\p_{x_j}y_j=\p_{y_j}x_j=0$. Adding the two equations and
summing over $j$ yields
\begin{align}
 \NH&=(X_1,\ldots,X_n,Y_1,\ldots,Y_n)=\nabla_z+2Jz\p_t,\notag\\
 \LH&=\sum_{j=1}^n(X_j^2+Y_j^2)
 =\Delta_z+4Jz\cdot\nabla_z\p_t+4|z|^2\p_{tt}.\label{op}
\end{align}

\Step{Distance and volume}
The Carnot--Carath\'eodory distance $d_H$ is the infimum of
$\int|\dot z|$ over absolutely continuous joining curves with
$\dot t=2Jz\cdot\dot z$ almost everywhere. Left translation preserves
this relation and the length. Dilation by $r$ preserves the relation
and multiplies length by $r$. Applying the inverse maps gives
\[
 d_H(\xi,\eta)=d_H(0,\eta^{-1}\circ\xi),\qquad
 d_H(\delta_r\xi,\delta_r\eta)=r d_H(\xi,\eta).
\]
A curve of length $l$ starting at zero satisfies $|z|\le l$
at every point and
$|t|\le2\int |z|\,|\dot z|\le2l^2$. Its endpoint satisfies
$\rho^4\le l^4+4l^4=5l^4$. Conversely the straight segment to
$(z,0)$ is horizontal since $Jz\cdot z=0$. For a square in the
$(x_1,y_1)$ plane, the change of the central coordinate along its
lift is
\[
 2\oint(y_1\dd x_1-x_1\dd y_1)
 =-4\,(\text{signed area of the square}).
\]
Take a square of side $\sqrt{|t|}/2$, choose the orientation to
give increment $t$, and left translate its lift to start at $(z,0)$.
The length of this second path is $2\sqrt{|t|}$. We have proved
\begin{equation}\label{compare}
 5^{-1/4}\rho(\xi)\le d_H(0,\xi)
 \le |z|+2\sqrt{|t|}\le3\rho(\xi).
\end{equation}
In particular the metric induces the Euclidean topology. Its closed
bounded balls are Euclidean closed and bounded, hence compact.
Every Cauchy sequence lies in such a ball and converges.
Write $B_r(\xi)$ for the open metric ball and $B_r=B_r(0)$.
The preceding invariances give
$B_r(\xi)=\{\xi\circ\delta_r\zeta:\zeta\in B_1\}$ and $|B_r(\xi)|=r^Q|B_1|$.
Projection on the horizontal coordinates decreases distance, since
$|z-w|\le\int|\dot z|$ on every joining curve.

\Step{Weak solutions and the two components}
The space $HW^{1,2}_{\rm loc}$ consists of locally square integrable
functions whose distributional derivatives $H_i$ are locally square
integrable. A pair in the class of Theorem~\ref{main} satisfies
\eqref{sys} weakly if for every $\varphi\in C_c^\infty(\HH)$
\begin{equation}\label{weak}
 \int\NH u\cdot\NH\varphi=\int v^p\varphi,\qquad
 \int\NH v\cdot\NH\varphi=\int u^q\varphi .
\end{equation}
The measure in these integrals is Haar measure. On an open subset
the same definition uses tests supported in that subset. The
integration by parts above identifies \eqref{weak} with the
distributional system.

We verify the action of rotations on this formulation. Since
$R_\theta J=JR_\theta$ and $R_\theta^\top R_\theta=I$,
\[
 J(R_\theta z)\cdot R_\theta w=R_\theta Jz\cdot R_\theta w=Jz\cdot w.
\]
Consequently $\rot_\theta$ is a group automorphism by \eqref{law}.
For any smooth $\varphi$,
\begin{align*}
 \NH(\varphi\circ\rot_\theta)(z,t)
 &=R_\theta^\top(\nabla_z\varphi)(R_\theta z,t)
     +2Jz\,(\p_t\varphi)(R_\theta z,t)\\
 &=R_\theta^\top(\NH\varphi)(R_\theta z,t),
\end{align*}
because $R_\theta^\top J R_\theta z=Jz$. In particular
$\LH(\varphi\circ\rot_\theta)=(\LH\varphi)\circ\rot_\theta$,
by applying the derivative formula twice and using orthogonality.
For $\psi=\varphi\circ\rot_{-\theta}$, change variables
$\eta=\rot_\theta\xi$ in a distributional test to get
\begin{align*}
 \int(u\circ\rot_\theta)(-\LH\varphi)
 &=\int u(\eta)(-\LH\psi)(\eta)\dd\eta
 =\int v(\eta)^p\psi(\eta)\dd\eta\\
 &=\int(v\circ\rot_\theta)^p\varphi .
\end{align*}
The other equation gives
$\int(v\circ\rot_\theta)(-\LH\varphi)=\int(u\circ\rot_\theta)^q\varphi$.
If $u\circ\rot_\theta=u$, subtraction yields
$\int((v\circ\rot_\theta)^p-v^p)\varphi=0$ for all $\varphi$.
Both powers are continuous, so equality holds at every point.
Strict monotonicity of $r\mapsto r^p$ on $[0,\infty)$ then gives
$v\circ\rot_\theta=v$. If $v$ is invariant, subtracting the
second equations instead gives $(u\circ\rot_\theta)^q=u^q$ and
therefore $u\circ\rot_\theta=u$.

\Step{Reduction to the standard action}
For $\zeta=(Z,t_0)$, central translation commutes with every rotation.
The conjugated action is therefore
\begin{equation}\label{shiftdef}
  \zeta^{-1}\circ\rot_\theta(\zeta\circ\xi)
 =\ax_{Z,\theta}(\xi)
 :=(-Z,0)\circ\rot_\theta\big((Z,0)\circ\xi\big).
\end{equation}
If a component $w$ satisfies $w\circ\ax_{Z,\theta}=w$, define
$\widetilde w(\xi)=w(\zeta^{-1}\circ\xi)$. Then
\[
  \widetilde w(\rot_\theta\xi)
  =w\bigl(\zeta^{-1}\circ\rot_\theta(\zeta\circ(\zeta^{-1}\circ\xi))\bigr)
  =w\bigl(\ax_{Z,\theta}(\zeta^{-1}\circ\xi)\bigr)
  =\widetilde w(\xi).
\]
The left invariance of the $H_i$ and the unit Jacobian of the map
$\xi\mapsto\zeta\circ\xi$
show by change of test function in \eqref{weak} that the translated
pair still solves the system. This proves the reduction for an
arbitrary fixed conjugating translation.

\subsection{Interior estimates and the potential representation}
Denote the positive fundamental solution of $-\LH$ by
\begin{equation}\label{fund}
 \Gamma(\xi,\eta)=c_n\rho(\eta^{-1}\circ\xi)^{2-Q}
 =c_n\bigl(|z-w|^4+(t-t'-2Jw\cdot z)^2\bigr)^{-n/2}.
\end{equation}
Here $c_n>0$ is fixed by $-\LH\Gamma(\cdot,\eta)=\delta_\eta$,
as in Folland \cite{fol73}. Indeed \eqref{law} gives
\[
 \eta^{-1}\circ\xi=(z-w,t-t'-2Jw\cdot z),\qquad
 (2-Q)/4=-n/2 .
\]
The inverse of this difference is $\xi^{-1}\circ\eta$, and
$\rho(\zeta^{-1})=\rho(\zeta)$. Hence
$\Gamma(\xi,\eta)=\Gamma(\eta,\xi)$.
We use the notation $G F(\xi)=\int\Gamma(\xi,\eta)F(\eta)\dd\eta$.

\begin{lemma}[Uniform singular-integral estimate]\label{uniformpotential}
Let \(K\Subset U\Subset V\) be compactly nested subsets of
\(\mathbb H^n\), and let \(0<\sigma<1\). Suppose \(f\) is supported in
\(V\) and
\[
 \|f\|_{L^\infty(V)}+[f]_{C^\sigma(V;d_H)}\le A.
\]
For \(r_{\xi,\eta}=\rho(\eta^{-1}\circ\xi)\), define
\[
 \mathcal T f(\xi)=
 \int_{r<1}T_\xi\Gamma(\xi,\eta)
       \bigl(f(\eta)-f(\xi)\bigr)\,d\eta
 +\int_{r\ge1}T_\xi\Gamma(\xi,\eta)f(\eta)\,d\eta .
\]
Then
\[
 \|\mathcal T f\|_{L^\infty(K)}
 +[\mathcal T f]_{C^\sigma(K;d_H)}
 \le C_{K,U,V,\sigma}A.
\]
The same assertion holds for \(H_{i,\xi}\Gamma\), with the first
term interpreted as an absolutely convergent integral.
\end{lemma}

\begin{proof}
Put \(\delta=d_H(\xi,\xi')\). Homogeneity and smoothness of the
kernel away from the pole give, whenever \(r_{\xi,\eta}\ge2\delta\),
\[
 |T_\xi\Gamma(\xi,\eta)|\le Cr^{-Q},\qquad
 |T_\xi\Gamma(\xi,\eta)-T_{\xi'}\Gamma(\xi',\eta)|
 \le C\delta r^{-Q-1}.
\]
The corresponding estimates for \(H_i\Gamma\) are \(Cr^{1-Q}\) and
\(C\delta r^{-Q}\). They follow by dilating the compact annulus
\(1/2\le\rho\le4\).

For the central derivative, split into \(r<2\delta\),
\(2\delta\le r<1\), and \(r\ge1\). The near part is bounded by
\[
 CA\int_{r<2\delta}r^{\sigma-Q}\,d\eta
 \le CA\delta^\sigma.
\]
In the middle part subtract \(f(\xi)\) and use the kernel difference
estimate. The resulting bound is
\[
 CA\delta\int_{2\delta}^{1}r^{\sigma-2}\,dr
 \le CA\delta^\sigma,
 \qquad 0<\sigma<1.
\]
The change from \(f(\xi)\) to \(f(\xi')\) is controlled by
\(|f(\xi)-f(\xi')|\le A\delta^\sigma\) and the same odd
cancellation. The far part is \(O(A\delta)\).

For \(H_i\Gamma\), the near part is \(O(A\delta)\), while the middle
part is bounded by
\[
 CA\delta\int_{2\delta}^{1}r^{-1}\,dr
 \le CA\delta^\sigma,
 \qquad 0<\sigma<1.
\]
Here we used the elementary bound
\(\delta\log(1/\delta)\le C_\sigma\delta^\sigma\) for
\(0<\delta\le\tfrac12\); the remaining range of \(\delta\) is absorbed
into the constant.
The far part is \(O(A\delta)\). Shell integration gives the stated
\(L^\infty\) bounds. All constants are uniform on
\(K\Subset U\Subset V\), proving the lemma.
\end{proof}
\begin{lemma}[Local compactness]\label{compact}
Let $\Omega$ be open. A locally uniformly bounded family of
nonnegative continuous weak solutions of \eqref{weak} is precompact
in $C^1_{\rm loc}(\Omega)$ in Euclidean coordinates. Every limit is
a weak solution. Wherever both components are positive they are
smooth. The same compactness conclusion holds on exhausting domains
when the bounds hold on every fixed compact subset for all sufficiently
large indices.
\end{lemma}
\begin{proof}
We derive the estimates in ordinary coordinates because passing to
the limit in the slice identities will require the derivative in $t$.

\Step{A localized representation}
Write $-\LH w=F$ for either equation. More generally the following
localization works for continuous distributional solutions with
locally bounded $F$. Choose open sets
$U\Subset V\Subset\Omega$ and a smooth cutoff $\chi$ with compact
support in $V$, equal to one near $\overline U$.
Using $\LH=\sum_i H_i^2$ and the product rule twice gives
\begin{align*}
 -\LH(\chi w)
 &=-\chi\LH w-w\LH\chi-2\sum_i(H_i\chi)(H_i w)\\
 &=\chi F-w\LH\chi
      -2\sum_i\big[H_i(wH_i\chi)-wH_i^2\chi\big]\\
 &=\chi F+w\LH\chi-2\sum_i H_i(wH_i\chi).
\end{align*}
For a smooth compactly supported $b$, integration against
$-\Delta_{H,\eta}\Gamma(\xi,\eta)=\delta_\xi(\eta)$ gives
$b(\xi)=G(-\LH b)(\xi)$. For compactly supported distributions
this identity holds distributionally by transposition, or by
smoothing with group translations before passing to the limit
\cite{fol75}. All derivatives of $\chi$ are supported a positive
distance from $\overline U$. Moving $H_i$ in the last term onto the
kernel gives the positive sign in
\begin{align}
 w(\xi)
 &=\int\Gamma(\xi,\eta)\chi(\eta)F(\eta)\dd\eta
    +\int w(\eta)D_\chi(\xi,\eta)\dd\eta,\label{local}\\
 D_\chi(\xi,\eta)
 &=\Gamma(\xi,\eta)\LH\chi(\eta)
     +2\sum_i (H_{i,\eta}\Gamma)(\xi,\eta)H_i\chi(\eta).\notag
\end{align}
The second integral and its derivatives of each fixed order on
$\overline U$ are bounded by constants times $\sup_V|w|$.
We next treat the singular integral in the first term.

\Step{The first horizontal derivatives}
For $r_{\xi,\eta}=\rho(\eta^{-1}\circ\xi)$, homogeneity of $\Gamma$,
$H_i$ and $T$ gives, off the pole,
\begin{equation}\label{homkern}
 |\Gamma|\le C r_{\xi,\eta}^{2-Q},\qquad
 |H_{i,\xi}\Gamma|\le C r_{\xi,\eta}^{1-Q},\qquad
 |T_\xi\Gamma|\le C r_{\xi,\eta}^{-Q}.
\end{equation}
Indeed $H_i(\varphi\circ\delta_r)=r(H_i\varphi)\circ\delta_r$
and $T(\varphi\circ\delta_r)=r^2(T\varphi)\circ\delta_r$.
Restrict the derivatives of $\Gamma(\cdot,0)$ to the compact
surface $\rho=1$ and then dilate. The same bounds hold at a
translated pole by left invariance. For any $0<b<Q$, using
$|\{\eta:r_{\xi,\eta}<r\}|=C r^Q$ gives
\begin{align}
 \int_{r_{\xi,\eta}<h}r_{\xi,\eta}^{b-Q}\dd\eta
 &\le C\sum_{k=0}^\infty
 (2^{-k-1}h)^{b-Q}(2^{-k}h)^Q\notag\\
 &=C2^{Q-b}h^b\sum_{k=0}^\infty 2^{-kb}
 \le C_b h^b .\label{shell}
\end{align}
In particular $b=2$ proves continuity of the first integral in
\eqref{local} by removing a uniformly small neighborhood of the pole
and then using continuity of the remaining kernel. Thus the formula
holds pointwise.

For a precise regularization let $\zeta$ be smooth, zero on $[0,1]$
and one on $[2,\infty)$, with $0\le\zeta\le1$. Put
$\Gamma_\epsilon=\Gamma\zeta(r_{\xi,\eta}/\epsilon)$.
On the transition region $\epsilon<r_{\xi,\eta}<2\epsilon$,
$|H_{i,\xi}r_{\xi,\eta}|\le C$ by degree zero, and hence
\[
 \left|\Gamma\zeta'(r_{\xi,\eta}/\epsilon)
          H_{i,\xi}r_{\xi,\eta}/\epsilon\right|
 \le C\epsilon^{1-Q}.
\]
The integral of this bound is $O(\epsilon)$, and the removed part
of $H_{i,\xi}\Gamma$ also has integral $O(\epsilon)$ by
\eqref{shell} with $b=1$. The regularized potentials converge
locally uniformly by the estimate with $b=2$. Their horizontal
derivatives converge locally uniformly as well, so
\[
 H_{i,\xi}G(\chi F)(\xi)
 =\int H_{i,\xi}\Gamma(\xi,\eta)\chi(\eta)F(\eta)\dd\eta .
\]
On a fixed compact subset this gives a bound by $C\sup_V|F|$.
For each fixed $\epsilon>0$ the regularized kernels are smooth on
the product of the two compact sets. The bounds on the errors are
uniform over the family. This proves equicontinuity of the
horizontal derivatives on smaller compact subsets.

\Step{Continuity of the sources}
On compact subsets of $U$ the preceding uniform horizontal
derivative bound implies a uniform Lipschitz estimate in $d_H$.
For close points take a horizontal path of length less than twice
their distance. If the distance is small enough, the path stays
inside $U$. Integrating the derivative along it bounds the increment
by the length times $\sup_U|\NH w|$. One may first perform this
argument for the smooth regularizations in \eqref{local} and then
use the uniform convergence just proved. For separated points the
uniform bound on the functions gives the same estimate with a larger
constant.

For $0\le x\le y\le A$ and $\kappa\ge1$,
$y^\kappa-x^\kappa\le\kappa A^{\kappa-1}(y-x)$.
For $0<\kappa<1$ and $h=y-x>0$, the derivative of
$(x+h)^\kappa-x^\kappa$ for $x>0$ equals
$\kappa((x+h)^{\kappa-1}-x^{\kappa-1})\le0$.
Its maximum at $x=0$ is $h^\kappa$. Taking $\kappa=p$ for $v$
and $\kappa=q$ for $u$ shows that, for any fixed
$0<\sigma<\min\{1,p,q\}$, both sources are uniformly
$\sigma$-H\"older in $d_H$ on smaller compact subsets.
Repeat \eqref{local} with a cutoff supported in such a subset.
The resulting function $f=\chi F$, extended by zero, is bounded,
has fixed compact support and is uniformly $\sigma$-H\"older.
Indeed one bounds the difference of the product by
$\|\chi\|_\infty |F(\eta)-F(\xi)|
 +\|F\|_\infty|\chi(\eta)-\chi(\xi)|$ near the support, and uses
boundedness for separated points.

\Step{Cancellation for the central derivative}
The last bound in \eqref{homkern} has order $-Q$.
To obtain convergence at the pole, put
$\eta^{-1}\circ\xi=(Z,\tau)$, so that $T_\xi=\p_\tau$ on functions
of this difference. In particular
\[
 T_\xi\Gamma=-n c_n\tau(|Z|^4+\tau^2)^{-n/2-1},\qquad
 T_\xi r_{\xi,\eta}=\frac{\tau}{2r_{\xi,\eta}^3}.
\]
Thus $|T_\xi r_{\xi,\eta}|\le(2r_{\xi,\eta})^{-1}$. The two terms
of $T_\xi\Gamma_\epsilon$ are odd in $\tau$, since the cutoff
depends only on $r_{\xi,\eta}$. They obey
\[
 |T_\xi\Gamma_\epsilon|\le C r_{\xi,\eta}^{-Q},
\]
as the cutoff derivative is bounded on the transition region by
$C r_{\xi,\eta}^{2-Q}/(\epsilon r_{\xi,\eta})\le C' r_{\xi,\eta}^{-Q}$.
For fixed $\xi$ the map $\eta\mapsto\eta^{-1}\circ\xi$ preserves
measure. The domain $r_{\xi,\eta}<1$ is invariant under
$(Z,\tau)\mapsto(Z,-\tau)$. Hence
$\int_{r_{\xi,\eta}<1}T_\xi\Gamma_\epsilon(\xi,\eta)\dd\eta=0$.
Subtracting $f(\xi)$ in this domain after differentiating the
regularized integral gives, for $\epsilon<1/2$,
\begin{align*}
 T_\xi\int\Gamma_\epsilon(\xi,\eta)f(\eta)\dd\eta
 &=\int_{r_{\xi,\eta}<1}T_\xi\Gamma_\epsilon(\xi,\eta)
            \big(f(\eta)-f(\xi)\big)\dd\eta\\
 &\quad+\int_{r_{\xi,\eta}\ge1}T_\xi\Gamma(\xi,\eta)f(\eta)\dd\eta .
\end{align*}
By \eqref{compare},
$|f(\eta)-f(\xi)|\le C r_{\xi,\eta}^\sigma$. The difference
between the right side and its version with $\Gamma$ throughout
is bounded by
\[
 C\int_{r_{\xi,\eta}<2\epsilon}r_{\xi,\eta}^{\sigma-Q}\dd\eta
 \le C'\epsilon^\sigma
\]
by \eqref{shell}. This estimate is uniform for $\xi$ in a fixed
compact set and for all members of the family. Fixed-$\epsilon$
equicontinuity alone would not be sufficient, because its modulus could
depend on $\epsilon$. The uniform singular-integral estimate in
Lemma~\ref{uniformpotential} instead gives, for every $K\Subset U$ and
all $0<\epsilon<1/2$,
\[
 \|T G_\epsilon f\|_{L^\infty(K)}
 +[T G_\epsilon f]_{C^\sigma(K;d_H)}
 \le C_K\|f\|_{C^\sigma(V;d_H)}.
\]
Hence the central derivatives are uniformly bounded and equicontinuous,
and the limit as $\epsilon\downarrow0$ is legitimate in $C^0(K)$.

\Step{Compactness and passage to the equations}
For a smooth regularized potential $w_\epsilon$ including the
smooth remainder of \eqref{local}, one has
\[
 \p_{x_j}w_\epsilon=X_jw_\epsilon-2y_jTw_\epsilon,\qquad
 \p_{y_j}w_\epsilon=Y_jw_\epsilon+2x_jTw_\epsilon .
\]
All terms on the right converge uniformly on compact sets. The
same is true of $w_\epsilon$ itself. The fundamental theorem of
calculus on short coordinate segments now identifies the limiting
derivatives with the ordinary first derivatives of $w$. This
proves uniform bounds and equicontinuity in ordinary $C^1$ on
each smaller compact set.

Apply Arzel\`a--Ascoli to both functions and all their first
derivatives, first on one compact subset and then along a compact
exhaustion. The diagonal subsequence converges in $C^1_{\rm loc}$.
When the original domains exhaust $\Omega$, only finitely many
indices need be discarded at each fixed stage. On the compact
support of any test function, the horizontal derivatives converge
uniformly. The power inequalities above give uniform convergence
of $v_j^p$ to $v^p$ and of $u_j^q$ to $u^q$. Thus the two limits
in \eqref{weak} are
\[
 \int\NH u\cdot\NH\varphi
 =\lim_j\int v_j^p\varphi=\int v^p\varphi,\qquad
 \int\NH v\cdot\NH\varphi
 =\lim_j\int u_j^q\varphi=\int u^q\varphi .
\]

\Step{Higher regularity where both components are positive}
For completeness define the right invariant fields
$\widehat H_i=\p_{z_i}-2(Jz)_iT$.
They commute with $T$ and every $H_k$, since
$[\widehat H_i,H_k]=2(J_{ki}+J_{ik})T=0$.
All compositions $D$ of these fields and $T$ therefore commute with
$\LH$. On a relatively compact neighborhood where $u,v$ have a
positive lower bound, the functions $r\mapsto r^p,r^q$ and their
derivatives are smooth and bounded on the relevant compact interval.
Assume by induction that $u,v\in C^j$ there for $j\ge1$.
For every composition $D$ of length $j$ we have in distributions
\[
 -\LH(Du)=D(v^p),\qquad -\LH(Dv)=D(u^q).
\]
The right sides are continuous and locally bounded, so the
horizontal derivative estimate and the path argument above show
that $Du,Dv$ are locally Lipschitz in $d_H$. The same is true for
shorter compositions because they are $C^1$. By repeated product
and chain rules $D(v^p)$ and $D(u^q)$ are finite sums of products
of such functions and smooth functions of $u,v$. They are locally
Lipschitz in $d_H$ as well. The central derivative argument now
gives $Du,Dv\in C^1$ locally. Since
$\p_{z_i}=\widehat H_i+2(Jz)_iT$, every ordinary derivative of
order $j$ is a linear combination, with smooth coefficients, of
these compositions of length at most $j$. Hence $u,v\in C^{j+1}$
locally. Starting at $j=1$ proves smoothness.
\end{proof}

\begin{lemma}[Positive potentials]\label{potlemma}
Every nonnegative continuous entire weak solution of \eqref{weak}
is either identically zero in both components or strictly positive
in both. In the latter case
\begin{equation}\label{rep}
 u=G(v^p),\qquad v=G(u^q).
\end{equation}
Both integrals are finite at every point.
\end{lemma}
\begin{proof}
\Step{Comparison with compactly supported sources}
Choose a smooth nonincreasing profile $\chi$ on $[0,\infty)$,
equal to one on $[0,1]$ and zero on $[2,\infty)$, and set
$\chi_j(\eta)=\chi(\rho(\eta)/j)$. These cutoffs are smooth even at
zero, are increasing in $j$ and tend pointwise to one. Define
\[
 U_j(\xi)=\int\Gamma(\xi,\eta)\chi_j(\eta)v(\eta)^p\dd\eta,\qquad
 V_j(\xi)=\int\Gamma(\xi,\eta)\chi_j(\eta)u(\eta)^q\dd\eta.
\]
The compact support and boundedness of each source, together with
\eqref{homkern}--\eqref{shell}, give continuous potentials with
locally bounded horizontal derivatives. Testing \eqref{fund} and
integrating in $\eta$ gives
$-\LH U_j=\chi_jv^p$ and $-\LH V_j=\chi_ju^q$.
For fixed $j$ choose $R_j$ containing both supports in $B_{R_j}$.
If $d_H(0,\xi)>2R_j$, the triangle inequality shows that on these
supports $d_H(\xi,\eta)\ge d_H(0,\xi)/2$. Hence
\[
 0\le U_j(\xi)+V_j(\xi)
 \le C d_H(0,\xi)^{2-Q}\int\chi_j(v^p+u^q)\longrightarrow0
 \quad\text{as }d_H(0,\xi)\to\infty .
\]
The exponent $2-Q$ is negative for every $n\ge1$.

For $\e>0$ set
$\psi=(U_j-u-\e)_+$ and $\phi=(V_j-v-\e)_+$.
Since $u,v\ge0$, the decay just proved makes both functions compactly
supported. The chain rule for the positive part gives
\[
 \NH\psi=\ind_{\{U_j-u>\e\}}\NH(U_j-u),\qquad
 \NH\phi=\ind_{\{V_j-v>\e\}}\NH(V_j-v).
\]
One obtains this rule by using smooth approximations to $r_+$
with derivative zero on $r\le0$, between zero and one on
$0<r<1/k$ and equal to one on $r\ge1/k$, and passing to the limit
in $L^2_{\rm loc}$. Compactly supported $HW^{1,2}$ tests are
admissible by smoothing with an approximate identity of left
translations. These translations commute with the $H_i$, so both
the tests and their first horizontal derivatives converge in
$L^2$ on a common compact neighborhood. The sources are bounded on
that neighborhood. Subtracting the two equations for $U_j,u$ and
then the equations for $V_j,v$ yields
\begin{align*}
 \int|\NH\psi|^2
 &=\int\NH(U_j-u)\cdot\NH\psi
 =\int(\chi_j-1)v^p\psi\le0,\\
 \int|\NH\phi|^2
 &=\int\NH(V_j-v)\cdot\NH\phi
 =\int(\chi_j-1)u^q\phi\le0 .
\end{align*}
Each squared norm is nonnegative, hence each horizontal derivative
of both functions vanishes. If $b$ denotes either test function,
$-4Tb=X_1Y_1b-Y_1X_1b=0$ in distributions, and then
$\p_{z_i}b=H_i b-2(Jz)_iTb=0$. A distribution with zero ordinary
gradient is constant on this connected group. Compact support and
continuity imply $b=0$ everywhere. Thus $U_j\le u+\e$ and
$V_j\le v+\e$. Letting $\e\downarrow0$ and then using monotone
convergence in $j$ gives
\begin{equation}\label{potbounds}
 0\le G(v^p)\le u,\qquad 0\le G(u^q)\le v .
\end{equation}
This proves pointwise finiteness. If $u$ is positive at a point,
it is bounded below by a positive constant on some ball. The
integral of $\Gamma(\xi,\cdot)u^q$ over this ball is strictly
positive for every $\xi$. Thus $v>0$ everywhere by \eqref{potbounds},
and the first inequality gives $u>0$ everywhere. If $v$ is the
component initially known to be nonzero, the first inequality gives
$u>0$, and the second gives $v>0$.

\Step{Removal of harmonic remainders}
On compact sets $0\le U_j\le u$ and $0\le V_j\le v$.
For any smooth compactly supported $\varphi$ we can therefore pass
to the limit on both sides of
\[
 \int U_j(-\LH\varphi)=\int\chi_jv^p\varphi,\qquad
 \int V_j(-\LH\varphi)=\int\chi_ju^q\varphi .
\]
Subtracting the limiting identities from the original weak equations
gives
\[
 h_u=u-G(v^p)\ge0,\qquad h_v=v-G(u^q)\ge0,\qquad
 \LH h_u=\LH h_v=0 .
\]
Both remainders are smooth in the distributional sense by
hypoellipticity \cite{hor}. To identify their pointwise values,
fix $\xi$ in a compact set contained in $B_R$. For $\eta$ outside
$B_{2R}$, comparison \eqref{compare} and the triangle inequality
give
\[
 \Gamma(\xi,\eta)\le C d_H(0,\eta)^{2-Q}\le C'\Gamma(0,\eta).
\]
After multiplication by the source this is integrable by
\eqref{potbounds} at zero. The far parts are continuous by dominated
convergence. For the near parts, the contribution from
$r_{\xi,\eta}<h$ is uniformly $O(h^2)$ by \eqref{shell}, and a
smooth cutoff away from the pole leaves a continuous integral.
Both potentials are continuous, so the smooth representatives of
the remainders agree with the displayed differences at every point.

For either $h=h_u$ or $h=h_v$ put $h_0=\inf_{\HH}h$. Apply the
Harnack inequality \cite{bony} on fixed nested balls to the positive
harmonic function $h(\delta_R\xi)-h_0+\e$. Harmonicity follows
from $\LH(h\circ\delta_R)=R^2(\LH h)\circ\delta_R$.
Scaling back gives, with $C$ independent of $R$ and $\e$,
\[
 \sup_{B_R}(h-h_0+\e)\le C\inf_{B_R}(h-h_0+\e).
\]
For fixed $\xi$ and large $R$ the left side dominates
$h(\xi)-h_0+\e$. The infimum on the right decreases to $\e$ as
$R\to\infty$. Hence $0\le h(\xi)-h_0\le(C-1)\e$ for every
$\e>0$, proving constancy.

Denote these constants by $c_u,c_v\ge0$. Since
$u\ge c_u$, $v\ge c_v$ and $\Gamma(0,\eta)\ge cR^{2-Q}$ on $B_R$,
\begin{align*}
 v(0)&\ge\int_{B_R}\Gamma(0,\eta)u(\eta)^q\dd\eta
       \ge c\,c_u^q R^{2-Q}|B_R|=c\,c_u^q|B_1|R^2,\\
 u(0)&\ge\int_{B_R}\Gamma(0,\eta)v(\eta)^p\dd\eta
       \ge c\,c_v^p R^{2-Q}|B_R|=c\,c_v^p|B_1|R^2 .
\end{align*}
The left sides are fixed finite numbers. Letting $R\to\infty$
forces $c_u=c_v=0$, which proves \eqref{rep}.
\end{proof}

\subsection{The range \texorpdfstring{$pq\le1$}{pq at most one}}
\begin{lemma}\label{low}
Theorem~\ref{main} holds when $pq\le1$.
\end{lemma}
\begin{proof}
Suppose a positive solution as in Theorem~\ref{main} exists.
Write $U_R=\inf_{B_R}u$ and $V_R=\inf_{B_R}v$.
Continuity and positivity on the compact closure give $U_R,V_R>0$.
For $\xi,\eta\in B_R$, $d_H(\xi,\eta)\le2R$, so
$\rho(\eta^{-1}\circ\xi)\le2\cdot5^{1/4}R$ by \eqref{compare}.
Since $2-Q<0$, \eqref{fund} gives
$\Gamma(\xi,\eta)\ge cR^{2-Q}$. Restrict \eqref{rep} to $B_R$.
For each $\xi\in B_R$,
\begin{align*}
 u(\xi)&\ge\int_{B_R}\Gamma(\xi,\eta)v(\eta)^p\dd\eta
 \ge cR^{2-Q}|B_R|V_R^p=c_0R^2V_R^p,\\
 v(\xi)&\ge\int_{B_R}\Gamma(\xi,\eta)u(\eta)^q\dd\eta
 \ge cR^{2-Q}|B_R|U_R^q=c_0R^2U_R^q .
\end{align*}
Take the two infima and substitute the second inequality in the first to obtain
\[
 U_R\ge c_0R^2V_R^p
 \ge c_0R^2(c_0R^2U_R^q)^p
 =c_0^{1+p}R^{2+2p}U_R^{pq}.
\]
Division by $U_R^{pq}>0$ gives
$U_R^{1-pq}\ge c_0^{1+p}R^{2+2p}$. For $pq=1$ the left side
is exactly one. For $pq<1$ it is bounded above by
$u(0)^{1-pq}$ since $0\in B_R$. In either case the right side
tends to infinity as $R\to\infty$, a contradiction.
\end{proof}

\subsection{Scaling and doubling}
For the remainder of the proof assume $pq>1$ and \eqref{sub}.
Set
\begin{equation}\label{pars}
 a=\frac1{q+1},\quad b=\frac1{p+1},\quad
 \gamma=Qs-m,\quad d=\alpha+\beta+2,\quad
 M=u^{1/\alpha}+v^{1/\beta}.
\end{equation}
To check the scaling relations first subtract the exponents on
the two sides of each equation. By \eqref{ab},
\[
 p\beta-\alpha=\frac{2p(q+1)-2(p+1)}{pq-1}=2,\qquad
 q\alpha-\beta=\frac{2q(p+1)-2(q+1)}{pq-1}=2 .
\]
It follows that
\begin{align*}
 (q+1)\alpha&=q\alpha+\alpha=\beta+2+\alpha=d,\\
 (p+1)\beta&=p\beta+\beta=\alpha+2+\beta=d .
\end{align*}
Using $s=a+b$ we also obtain
\begin{align}
 1-s&=\frac{(p+1)(q+1)-(p+1)-(q+1)}{(p+1)(q+1)}
      =\frac{pq-1}{(p+1)(q+1)}>0,\notag\\
 d&=\frac{2(p+1)+2(q+1)+2(pq-1)}{pq-1}
   =\frac{2(p+1)(q+1)}{pq-1}=\frac{2}{1-s},\notag\\
 \gamma&=Qs-(Q-2)=2-Q(1-s)=2-\frac{2Q}{d}
       =\frac{2(d-Q)}{d}>0 .\label{degrees}
\end{align}
Thus $d>Q=m+2$, or equivalently $\alpha+\beta>m$. Conversely
$d>Q$ implies $\gamma>0$ and hence \eqref{sub}.
For $x_0\in\HH$ and $r>0$ set $\Phi(\xi)=x_0\circ\delta_r\xi$ and
\begin{equation}\label{sc}
 u_{x_0,r}(\xi)=r^\alpha u(\Phi(\xi)),\qquad
 v_{x_0,r}(\xi)=r^\beta v(\Phi(\xi)).
\end{equation}
For any smooth $w$, the $i$th derivative satisfies
\[
 H_i(w\circ\Phi)
  =H_i\bigl(\xi\mapsto w(x_0\circ\delta_r\xi)\bigr)
  =r\bigl(\xi\mapsto(H_iw)(x_0\circ\delta_r\xi)\bigr)
 =r(H_iw)\circ\Phi .
\]
Applying the formula to $H_iw$ and summing gives
$\LH(w\circ\Phi)=r^2(\LH w)\circ\Phi$. Positivity and
Lemma~\ref{compact} justify pointwise differentiation. Hence
\begin{align*}
 -\LH u_{x_0,r}
 &=r^{\alpha+2}v(\Phi)^p
 =r^{\alpha+2}(r^{-\beta}v_{x_0,r})^p
 =r^{\alpha+2-p\beta}v_{x_0,r}^{\,p}=v_{x_0,r}^{\,p},\\
 -\LH v_{x_0,r}
 &=r^{\beta+2}u(\Phi)^q
 =r^{\beta+2}(r^{-\alpha}u_{x_0,r})^q
 =r^{\beta+2-q\alpha}u_{x_0,r}^{\,q}=u_{x_0,r}^{\,q}.
\end{align*}
Moreover
\[
 u_{x_0,r}^{1/\alpha}+v_{x_0,r}^{1/\beta}
 =r\,u(\Phi)^{1/\alpha}+r\,v(\Phi)^{1/\beta}=rM(\Phi).
\]
In particular the choice $r=1/M(x_0)$ gives value one at $\xi=0$.
To control a neighborhood at the same time we use the following
selection procedure.

\begin{lemma}[Doubling selection]\label{double}
Let $M$ be continuous and positive on $\HH$. Given $x\in\HH$ and
$k>0$, there is $x_0$ such that
\begin{equation}\label{selection}
 M(x_0)\ge M(x),\quad d_H(x_0,x)\le\frac{2k}{M(x)},\quad
 M\le2M(x_0)\ \text{on }B_{k/M(x_0)}(x_0).
\end{equation}
\end{lemma}
\begin{proof}
This is the complete-space case of the doubling lemma of
Pol\'a\v cik, Quittner and Souplet \cite[Lemma~5.1]{pqs}.
Put $y_0=x$. At step $i$ test whether
$M\le2M(y_i)$ throughout $B_{k/M(y_i)}(y_i)$. If the answer is
affirmative, stop. Otherwise choose a point $y_{i+1}$ in that ball
where $M(y_{i+1})>2M(y_i)$. Repeating the strict inequality gives
$M(y_i)\ge2^i M(x)$, and hence
\[
 d_H(y_i,y_{i+1})<\frac{k}{M(y_i)}
 \le\frac{k}{2^iM(x)}.
\]
For integers $j>i\ge0$ the triangle inequality yields
\begin{align*}
 d_H(y_i,y_j)
 &\le\sum_{\ell=i}^{j-1}d_H(y_\ell,y_{\ell+1})
 \le\frac{k}{M(x)}\sum_{\ell=i}^{j-1}2^{-\ell}\\
 &=\frac{2^{1-i}k}{M(x)}(1-2^{-(j-i)})
 <\frac{2^{1-i}k}{M(x)} .
\end{align*}
An infinite procedure would give a Cauchy sequence converging to
some $y_\infty\in\HH$ by completeness. Continuity would give
$M(y_i)\to M(y_\infty)<\infty$, contradicting
$M(y_i)\ge2^iM(x)\to\infty$. If the procedure stops at $y_j$,
put $x_0=y_j$. The lower bound on $M(y_j)$ gives the first part
of \eqref{selection}. Taking $i=0$ gives the distance estimate,
which is automatic for $j=0$. The stopping rule gives the last
part of \eqref{selection}.
\end{proof}

\section{Rescaling the circle action and decay away from the axis}\label{axis}
We continue under $pq>1$ and \eqref{sub}. The distance of the
point $(z,t)$ from the axis $\{0\}\times\R$ in the horizontal
variables is $|z|$. We first determine how this distance changes
under the rescaling \eqref{sc} and how it affects the limiting symmetry.

\subsection{Central translations and the rescaled action}
\begin{proposition}[Euclidean Liouville input]\label{euclidinput}
Let \(m\ge3\), \(p,q>0\), and \(pq>1\). Assume
\[
 \frac1{p+1}+\frac1{q+1}>\frac{m-2}{m}.
\]
Then
\[
 -\Delta U=V^p,\qquad -\Delta V=U^q
 \quad\text{in }\mathbb R^m
\]
has no positive entire classical solution. We use this result in the
no-growth form stated in OpenAI, Theorem 1.1, and Mitidieri, Theorem 1.1.
No finite-energy or boundedness assumption is added here.
\end{proposition}
\begin{lemma}[Central invariance]\label{euclid}
A positive entire solution of \eqref{sys} cannot be independent of
$t$ in both components.
\end{lemma}
\begin{proof}
Suppose $u(z,t)=u_0(z)$ and $v(z,t)=v_0(z)$. Both functions are
smooth by positivity and Lemma~\ref{compact}. In \eqref{op} the
terms with $\p_{tt}$ and $\nabla_z\p_t$ vanish, so
\[
 -\Delta_z u_0=v_0^p,\qquad -\Delta_z v_0=u_0^q
 \qquad\text{on }\R^m .
\]
For $m\ge3$, the difference between the two critical values is
\[
 \frac{Q-2}{Q}-\frac{m-2}{m}
 =\frac{m}{m+2}-\frac{m-2}{m}
 =\frac{m^2-(m-2)(m+2)}{m(m+2)}
 =\frac{4}{m(m+2)}>0.
\]
In particular $s>(m-2)/m$. The unweighted Euclidean theorem of
\cite{oai}, also proved in \cite[Theorem~1.1]{mit26}, excludes
this positive classical entire pair.

For $m=2$, let $D_r=\{z\in\R^2:|z|<r\}$ and denote the circular
mean by
\[
 \overline u_0(r)=\frac1{2\pi}\int_{S^1}u_0(r\omega)\dd\omega .
\]
Here $\dd\omega$ denotes arc length on the unit circle. The
outward unit normal at $r\omega$ is $\omega$, and arc length
there is $r\dd\omega$. Differentiation and the divergence theorem
therefore give
\begin{align*}
 2\pi r\overline u_0'(r)
 &=r\int_{S^1}\nabla_z u_0(r\omega)\cdot\omega\dd\omega
 =\int_{\p D_r}\p_\nu u_0\dd S\\
 &=\int_{D_r}\Delta_z u_0\dd z
 =-\int_{D_r}v_0^p\dd z .
\end{align*}
Since $c=\int_{D_1}v_0^p\dd z>0$, it follows for $R>1$ that
\[
 \overline u_0(R)-\overline u_0(1)
 =\int_1^R\overline u_0'(r)\dd r
 \le-\frac{c}{2\pi}\int_1^R\frac{\dd r}{r}
 =-\frac{c}{2\pi}\log R.
\]
The upper bound for $\overline u_0(R)$ becomes negative for large
$R$, in contradiction with positivity.
\end{proof}

\begin{lemma}[Limit of the conjugated action]\label{axislimit}
Suppose $x_0=(z_0,t_0)$ and $r>0$. In the coordinates
$\xi\mapsto x_0\circ\delta_r\xi$, the rotation $\rot_\theta$
is represented by $\ax_{Z,\theta}$ of \eqref{shiftdef} with
$Z=z_0/r$. If $|Z_j|\to\infty$, then for each $c\in\R$,
\begin{equation}\label{limitaction}
 \ax_{Z_j,c/|Z_j|^2}(w,\tau)\longrightarrow (w,\tau-2c)
\end{equation}
locally uniformly. If $Z_j\to Z$ and $\theta$ is fixed, the limit
is $\ax_{Z,\theta}$ locally uniformly.
\end{lemma}
\begin{proof}
Set $\Phi(\xi)=x_0\circ\delta_r\xi$. Left multiplication by
$x_0^{-1}$ followed by $\delta_{1/r}$ gives
$\Phi^{-1}(\eta)=\delta_{1/r}(x_0^{-1}\circ\eta)$.
Since $\delta_{1/r}$ preserves the group law and commutes with
$\rot_\theta$,
\begin{align*}
 \Phi^{-1}\rot_\theta\Phi(\xi)
 &=\delta_{1/r}\big(x_0^{-1}\circ
           \rot_\theta(x_0\circ\delta_r\xi)\big)\\
 &=\delta_{1/r}(x_0^{-1})\circ
           \rot_\theta\big(\delta_{1/r}(x_0)\circ\xi\big)\\
 &=(-Z,-t_0/r^2)\circ\rot_\theta\big((Z,t_0/r^2)\circ\xi\big).
\end{align*}
For $\xi=(w,\tau)$, the inner product in the group is
\[
 (Z,t_0/r^2)\circ(w,\tau)
 =(Z+w,t_0/r^2+\tau+2JZ\cdot w).
\]
After rotation the horizontal coordinate is $R_\theta(Z+w)$
and the central coordinate is unchanged. Left multiplication by
$(-Z,-t_0/r^2)$ cancels the terms involving $t_0/r^2$. We obtain
the same expression as for $t_0=0$, namely $\ax_{Z,\theta}\xi$.
Writing it as $(w',\tau')$ gives
\begin{align*}
 w'&=-Z+R_\theta(Z+w)=R_\theta w+(R_\theta-I)Z,\\
 \tau'&=\tau+2JZ\cdot w-2JZ\cdot R_\theta(Z+w).
\end{align*}
Now $R_\theta=I\cos\theta+J\sin\theta$ because $J^2=-I$.
As $JZ\cdot Z=0$ and $|JZ|=|Z|$, this implies
$JZ\cdot R_\theta Z=|Z|^2\sin\theta$. Consequently
\begin{equation}\label{centralcoord}
 \tau'=\tau-2|Z|^2\sin\theta+2JZ\cdot(I-R_\theta)w .
\end{equation}

For any $b\in\R^m$, integration of
$\p_\theta R_\theta b=JR_\theta b$ gives
$|(R_\theta-I)b|\le|\theta||b|$ since $JR_\theta$ is orthogonal.
Put $\theta_j=c/|Z_j|^2$ when $|Z_j|\to\infty$, discarding any
initial zero values of $Z_j$. On $|w|\le K$ we have
\begin{align*}
 |w'-w|
 &\le\frac{|c|}{|Z_j|^2}(K+|Z_j|),\\
 |2JZ_j\cdot(I-R_{\theta_j})w|
 &\le2|Z_j||\theta_j|K=\frac{2|c|K}{|Z_j|},\\
 \big||Z_j|^2\sin\theta_j-c\big|
 &\le |Z_j|^2|\sin\theta_j-\theta_j|
 \le\frac{|c|^3}{6|Z_j|^4}.
\end{align*}
These bounds and \eqref{centralcoord} prove \eqref{limitaction}.
For fixed $\theta$ and $Z_j\to Z$, the horizontal difference is
$(R_\theta-I)(Z_j-Z)$ and the central difference is
\[
 -2(|Z_j|^2-|Z|^2)\sin\theta+2J(Z_j-Z)\cdot(I-R_\theta)w .
\]
Both tend to zero uniformly on bounded sets.
\end{proof}

\subsection{Choice of the rescaling centers}
\begin{proposition}[Transverse estimate and bounded reduction]\label{reduction}
There is a constant $C=C(n,p,q)$ such that every Hopf-invariant
positive entire solution satisfies
\begin{equation}\label{point}
 |z|\big(u(z,t)^{1/\alpha}+v(z,t)^{1/\beta}\big)\le C .
\end{equation}
If such a solution exists, there also exists a bounded positive
entire solution invariant under the standard action \eqref{hopf}.
\end{proposition}
\begin{proof}
\Step{Normalization at a selected point}
We describe the common construction for the two assertions.
Let $(u_j,v_j)$ be positive entire solutions invariant under
\eqref{hopf}. They may all be the same solution. Put
$M_j=u_j^{1/\alpha}+v_j^{1/\beta}$. Given initial points
$y_j=(w_j,\tau_j)$, apply Lemma~\ref{double} with $k=j$ to $M_j$.
With $x_j=(z_j,t_j)$ the selected points and $r_j=1/M_j(x_j)$
we have
\begin{equation}\label{axisdouble}
 M_j(x_j)\ge M_j(y_j),\quad
 d_H(x_j,y_j)\le\frac{2j}{M_j(y_j)},\quad
 M_j\le2M_j(x_j)\quad\text{in }B_{jr_j}(x_j).
\end{equation}
Set $\Phi_j(\xi)=x_j\circ\delta_{r_j}\xi$ and
\[
 U_j(\xi)=r_j^\alpha u_j(\Phi_j\xi),\qquad
 V_j(\xi)=r_j^\beta v_j(\Phi_j\xi).
\]
These functions solve \eqref{sys} by \eqref{sc}. Also,
$d_H(x_j,\Phi_j\xi)=r_jd_H(0,\xi)$ and
\[
 U_j(\xi)^{1/\alpha}+V_j(\xi)^{1/\beta}
 =r_j M_j(\Phi_j\xi).
\]
The right side is one for $\xi=0$ and at most two for $\xi\in B_j$.
In particular $U_j\le2^\alpha$ and $V_j\le2^\beta$ there. On each
fixed compact set these estimates hold for all sufficiently large
$j$. By Lemma~\ref{compact} a subsequence converges in
$C^1_{\rm loc}$ to a nonnegative entire solution $(U,V)$. Taking
limits at zero and at each fixed point gives
\begin{equation}\label{axisnormal}
 U(0)^{1/\alpha}+V(0)^{1/\beta}=1,\qquad
 U^{1/\alpha}+V^{1/\beta}\le2\quad\text{on }\HH.
\end{equation}
The normalization excludes the zero pair, so both components are
strictly positive by Lemma~\ref{potlemma}.

\Step{Passing the invariance to the limit}
Write $Z_j=z_j/r_j$. By Lemma~\ref{axislimit},
$\Phi_j\ax_{Z_j,\theta}=\rot_\theta\Phi_j$. Thus for every $\theta$,
\begin{align*}
 U_j(\ax_{Z_j,\theta}\xi)
 &=r_j^\alpha u_j(\rot_\theta\Phi_j\xi)
 =r_j^\alpha u_j(\Phi_j\xi)=U_j(\xi),\\
 V_j(\ax_{Z_j,\theta}\xi)
 &=r_j^\beta v_j(\rot_\theta\Phi_j\xi)
 =r_j^\beta v_j(\Phi_j\xi)=V_j(\xi).
\end{align*}
For angles $\theta_j$ such that $\xi_j=\ax_{Z_j,\theta_j}\xi$
converges to $\eta$, choose a compact set $K$ containing $\eta$
and all $\xi_j$. Then
\[
 |U_j(\xi_j)-U(\eta)|
 \le \sup_K|U_j-U|+|U(\xi_j)-U(\eta)|\longrightarrow0
\]
by local uniform convergence and continuity. The same bound for
$V_j$ proves $U(\eta)=U(\xi)$ and $V(\eta)=V(\xi)$.

\Step{Proof of the transverse estimate}
If there is no uniform constant in \eqref{point}, choose the solutions
and initial points above so that $|w_j|M_j(y_j)>4j$.
The length of a horizontal curve equals the Euclidean length of
its horizontal projection. Taking an infimum over curves joining
$y_j$ to $x_j$ and then using \eqref{axisdouble} gives
\[
 |z_j-w_j|\le d_H(x_j,y_j)
 \le\frac{2j}{M_j(y_j)}<\frac{|w_j|}{2}.
\]
It follows that $|z_j|\ge |w_j|-|z_j-w_j|>|w_j|/2$ and
\[
 |Z_j|=|z_j|M_j(x_j)>
       \tfrac12 |w_j|M_j(y_j)>2j .
\]
For any $c\in\R$ take $\theta_j=c/|Z_j|^2$. Equation
\eqref{limitaction} and the preceding limit argument give
\[
 U(w,\tau)=U(w,\tau-2c),\qquad V(w,\tau)=V(w,\tau-2c).
\]
The subsequence defining $U,V$ was chosen before $c$ and $(w,\tau)$.
Given any $\tau,\tau'\in\R$, take $c=(\tau-\tau')/2$ to conclude
that both components are independent of the central coordinate.
This contradicts Lemma~\ref{euclid} and proves \eqref{point}.

\Step{Proof of the bounded reduction}
Fix a single positive Hopf-invariant solution and use it for every
$j$ in the construction, now with $y_j=0$. By \eqref{point} at
$x_j$, $|Z_j|=|z_j|M_j(x_j)\le C$. Passing to a further subsequence,
we have $Z_j\to Z$ for some $Z\in\R^m$. For each fixed $\theta$,
Lemma~\ref{axislimit} gives $\ax_{Z_j,\theta}\xi\to\ax_{Z,\theta}\xi$.
Hence $U,V$ are invariant under $\ax_{Z,\theta}$ for every $\theta$.
To move this axis to the standard one, put
\[
 \widetilde U(\xi)=U((-Z,0)\circ\xi),\qquad
 \widetilde V(\xi)=V((-Z,0)\circ\xi).
\]
The cancellation $(Z,0)\circ(-Z,0)=0$ gives
\[
 \ax_{Z,\theta}((-Z,0)\circ\xi)=(-Z,0)\circ\rot_\theta\xi .
\]
Thus $\widetilde U(\rot_\theta\xi)=\widetilde U(\xi)$ and
$\widetilde V(\rot_\theta\xi)=\widetilde V(\xi)$. Left translation
preserves the system and strict positivity. The global upper bound
in \eqref{axisnormal} is unchanged by this translation.
\end{proof}

\subsection{Decay and first derivatives on each slice}
\begin{lemma}[Uniform slice bounds]\label{decay}
Let $(u,v)$ be the bounded pair from Proposition~\ref{reduction}.
For all $r=|z|$ and $t\in\R$,
\begin{align}
 u+(1+r)|\nabla_z u|+(1+r)^2|u_t|&\le C(1+r)^{-\alpha},
 \label{decayu}\\
 v+(1+r)|\nabla_z v|+(1+r)^2|v_t|&\le C(1+r)^{-\beta}.
 \label{decayv}
\end{align}
The same constants work for all central translates of the pair.
\end{lemma}
\begin{proof}
For any $t_0\in\R$ the functions
$u(w,t_0+\tau),v(w,t_0+\tau)$ solve the system by left translation
by $(0,t_0)$. They are bounded by $2^\alpha,2^\beta$ on
$\{|w|<2,\ |\tau|<2\}$, independently of $t_0$.
Lemma~\ref{compact} bounds their first Euclidean derivatives on
$\{|w|\le1,\ \tau=0\}$ uniformly in $t_0$. For $r\le1$ we have
$1\le1+r\le2$ and $(1+r)^{-\alpha}\ge2^{-\alpha}$,
$(1+r)^{-\beta}\ge2^{-\beta}$. Enlarging the constant gives both
bounds in this range.

Let $R>1$ and fix $t_0\in\R$. Apply \eqref{sc} with center
$(0,t_0)$ and scale $R$. The resulting functions are
\[
 U(w,\tau)=R^\alpha u(Rw,t_0+R^2\tau),\qquad
 V(w,\tau)=R^\beta v(Rw,t_0+R^2\tau).
\]
Since $(u,v)$ has the standard symmetry, \eqref{point} applies to
this pair at $(Rw,t_0+R^2\tau)$. In $1/2<|w|<2$ it gives
\[
 U^{1/\alpha}+V^{1/\beta}
 =R M(Rw,t_0+R^2\tau)
 \le R\frac{C}{|Rw|}=\frac C{|w|}\le2C.
\]
Using the open set $\{1/2<|w|<2,\ |\tau|<2\}$ and its compact
subset $\{|w|=1,\ \tau=0\}$ in Lemma~\ref{compact}, we obtain
\[
 U+V+|\nabla_w U|+|\nabla_w V|+|U_\tau|+|V_\tau|\le C
 \qquad (|w|=1,\ \tau=0),
\]
uniformly in $R,t_0$. The central coordinate $t_0+R^2\tau$ does
not depend on $w$, so the chain rule at these points gives
\begin{align*}
 \nabla_w U&=R^{\alpha+1}\nabla_z u(Rw,t_0),&
 U_\tau&=R^{\alpha+2}u_t(Rw,t_0),\\
 \nabla_w V&=R^{\beta+1}\nabla_z v(Rw,t_0),&
 V_\tau&=R^{\beta+2}v_t(Rw,t_0).
\end{align*}
Taking $R=|z|=r$ and $w=z/r$ now yields at $(z,t_0)$
\begin{align*}
 u+r|\nabla_z u|+r^2|u_t|&\le Cr^{-\alpha},\\
 v+r|\nabla_z v|+r^2|v_t|&\le Cr^{-\beta}.
\end{align*}
As $r>1$, $1+r\le 2r$ and $r^{-\alpha}\le2^\alpha(1+r)^{-\alpha}$,
with the analogous inequality for $\beta$. These estimates give
\eqref{decayu}--\eqref{decayv}. All constants are independent of
$t_0$, as asserted.
\end{proof}

\section{The averaged fundamental solution}\label{avker}
\subsection{Averaging one horizontal variable}
Fix the bounded Hopf-invariant pair constructed in
Proposition~\ref{reduction}. Throughout this section put
\[
 f(z,t)=u(z,t)^q,\qquad g(z,t)=v(z,t)^p .
\]
In particular, $f(R_\theta w,t')=f(w,t')$ and
$g(R_\theta w,t')=g(w,t')$ for every $\theta,w,t'$.
We use the two identities in \eqref{rep} at a fixed point $(z,t)$.
The rotation $R_\theta$ has Jacobian one, since it is orthogonal
and connected to the identity. Making the substitution
$\widetilde w=R_\theta w$ in the first identity gives
\begin{align*}
 u(z,t)
 &=\intz\int_\R \Gamma((z,t),(\widetilde w,t'))
                   g(\widetilde w,t')\dd t'\dd\widetilde w\\
 &=\intz\int_\R \Gamma((z,t),(R_\theta w,t'))
                   g(R_\theta w,t')\dd t'\dd w\\
 &=\intz\int_\R \Gamma((z,t),(R_\theta w,t'))
                   g(w,t')\dd t'\dd w .
\end{align*}
For the second identity the same substitution gives
\begin{align*}
 v(z,t)
 &=\intz\int_\R \Gamma((z,t),(R_\theta w,t'))
                   f(R_\theta w,t')\dd t'\dd w\\
 &=\intz\int_\R \Gamma((z,t),(R_\theta w,t'))
                   f(w,t')\dd t'\dd w .
\end{align*}
The two left sides are independent of $\theta$. Integrate each
equality against $\dd\theta/(2\pi)$ on $[0,2\pi]$. The integrands
are nonnegative, so Tonelli's theorem allows the angular integral
to be taken first. From \eqref{law},
\[
 (R_\theta w,t')^{-1}\circ(z,t)
 =\big(z-R_\theta w,t-t'-2JR_\theta w\cdot z\big).
\]
The exponent in the fundamental solution is
$(2-Q)/4=-n/2$. Consequently we obtain
\begin{align}
 u(z,t)&=\intz\int_\R K(z,w,t-t')g(w,t')\dd t'\dd w,\notag\\
 v(z,t)&=\intz\int_\R K(z,w,t-t')f(w,t')\dd t'\dd w,\label{Krep}
\end{align}
where, writing $\tau=t-t'$,
\begin{equation}\label{defK}
 K(z,w,\tau)=\frac{c_n}{2\pi}\int_0^{2\pi}
 \bigl[|z-R_\theta w|^4+(\tau-2JR_\theta w\cdot z)^2\bigr]^{-n/2}
 \dd\theta .
\end{equation}
Both integrals in \eqref{Krep} are finite at every point by
Lemma~\ref{potlemma}. The source functions appearing in them are
exactly $v^p$ and $u^q$. In particular, no interchange of a
nonlinear power with an average is needed.

The possible singularity in \eqref{defK} is locally integrable
in the source variables for each fixed evaluation point. To see
this, put $\xi=(z,t)$ and $\eta=(R_\theta w,t')$. The map
$(w,t')\mapsto\eta^{-1}\circ\xi$ preserves Lebesgue measure by
\eqref{law}. As $(w,t')$ runs over a compact set and $\theta$ runs
over $[0,2\pi]$, the image lies in some $\{\rho\le A\}$, with $A$
independent of $\theta$. For $\zeta=\eta^{-1}\circ\xi$ the integral
near the pole is bounded using the volume scaling in \eqref{gauge},
\begin{align*}
 \int_{\rho(\zeta)\le1}\rho(\zeta)^{2-Q}\dd\zeta
 &\le\sum_{j=0}^{\infty}
     2^{(j+1)(Q-2)}|\{\rho\le2^{-j}\}|\\
 &=2^{Q-2}|\{\rho\le1\}|\sum_{j=0}^{\infty}2^{-2j}<\infty .
\end{align*}
The integral over $1<\rho\le A$ is bounded by $|\{\rho\le A\}|$.
These bounds are uniform in $\theta$ and thus remain valid after
averaging, up to the constant $c_n$. They concern bounded sets in
the source variables. The behavior for large central differences
will be computed separately.

\subsection{The phase, the sign of the derivative and scaling}
\begin{lemma}[The central kernel]\label{kernel}
Set
\[
 A_0=|z|^2+|w|^2,\qquad
 B_0=2|\langle z,w\rangle_{\C^n}|,\qquad
 l=(A_0^2+\tau^2)^{1/2}.
\]
For almost every pair $(z,w)$ we have, for every $\tau\in\R$,
\begin{equation}\label{Kformula}
 K(z,w,\tau)=\frac{c_n}{2\pi}
  \int_0^{2\pi}(l^2+B_0^2-2lB_0\cos\varphi)^{-n/2}\dd\varphi .
\end{equation}
The kernel is symmetric in $z,w$, even in $\tau$ and decreasing
for $\tau>0$. For $P(z,w,\tau)=-\tau\p_\tau K(z,w,\tau)$ one has
\begin{equation}\label{boundP}
 0\le P\le 2nK=mK.
\end{equation}
For any $\sigma\in\R$,
\begin{align}
 K(e^\sigma z,e^\sigma w,\tau)
 &=e^{-m\sigma}K(z,w,e^{-2\sigma}\tau),\label{Kscale}\\
 \frac{\diff}{\diff\sigma}K(e^\sigma z,e^\sigma w,\tau)
 &=(-mK+2P)(e^\sigma z,e^\sigma w,\tau),\label{Kder}\\
 e^{-m|\sigma|}K(z,w,\tau)\le{}&
 K(e^\sigma z,e^\sigma w,\tau)\le e^{m|\sigma|}K(z,w,\tau).
 \label{Kmajor}
\end{align}
\end{lemma}
\begin{proof}
\Step{Removal of the phase}
Write $C=z\cdot w$ and $S=z\cdot Jw$. Since $J^2=-I$,
\[
 R_\theta=I\cos\theta+J\sin\theta,\qquad
 JR_\theta=J\cos\theta-I\sin\theta .
\]
It follows that
\begin{align*}
 z\cdot R_\theta w&=C\cos\theta+S\sin\theta,\\
 z\cdot JR_\theta w&=S\cos\theta-C\sin\theta,\\
 z\cdot R_\theta w+i z\cdot JR_\theta w
 &=(\cos\theta-i\sin\theta)(C+iS).
\end{align*}
If $z=x+iy$ and $w=X+iY$, then
$C=x\cdot X+y\cdot Y$ and $S=x\cdot Y-y\cdot X$.
Thus $\sum_j\overline{z_j}w_j=C+iS$, so $2|C+iS|=B_0$.
Moreover $|z-R_\theta w|^2=A_0-2z\cdot R_\theta w$.
The quantity raised to the power $-n/2$ in \eqref{defK} is
therefore
\begin{align*}
 &(A_0-2z\cdot R_\theta w)^2+(\tau-2z\cdot JR_\theta w)^2\\
 &\hspace{12mm}=\big|A_0+i\tau-2e^{-i\theta}(C+iS)\big|^2.
\end{align*}
For $B_0>0$ write $2(C+iS)=B_0e^{i\psi}$ and
$A_0+i\tau=le^{i\omega}$. Expanding the squared modulus gives
\[
 |le^{i\omega}-B_0e^{i(\psi-\theta)}|^2
 =l^2+B_0^2-2lB_0\cos(\theta+\omega-\psi).
\]
The substitution $\varphi=\theta+\omega-\psi$ traverses an
interval of length $2\pi$. Periodicity gives \eqref{Kformula}.
If $B_0=0$, the squared modulus is $l^2$ at every angle, which
gives the same formula directly.

\Step{The exceptional set}
Cauchy--Schwarz and $(|z|-|w|)^2\ge0$ imply
\[
 B_0\le2|z||w|\le |z|^2+|w|^2=A_0.
\]
The set where $A_0=B_0$ is contained in $\{|z|=|w|\}$. For each
fixed $z$, its section in $w$ is contained in a sphere, or in a
singleton for $z=0$, and hence is null. The same holds with the
roles reversed. Fubini's theorem gives a null set of pairs.
This set is independent of $\tau$ and unchanged by simultaneous
horizontal dilation. In integrations we may set both $K$ and
$P$ equal to zero there, without changing \eqref{Krep} at any
point. All pointwise computations below are on $A_0>B_0$.

\Step{Differentiation with respect to the central difference}
The symmetry in $z,w$ follows from the definitions of $A_0,B_0$,
and $\tau$ enters \eqref{Kformula} only through $\tau^2$. Put
\[
 D_\varphi=l^2+B_0^2-2lB_0\cos\varphi,\qquad
 k_\varphi=D_\varphi^{-n/2}.
\]
We have
\[
 D_\varphi=(l-B_0)^2+2lB_0(1-\cos\varphi)
 \ge(A_0-B_0)^2>0.
\]
For the fixed pair and any bounded $\tau$-interval, the angular
integrand and all its $\tau$ derivatives are continuous and bounded
on the compact product with $[0,2\pi]$. This justifies
differentiation of \eqref{Kformula} under the angular integral.
In particular, the shift of angle used above has already been
eliminated by periodicity. Since $l'=\tau/l$, we obtain
\begin{align*}
 \p_\tau D_\varphi
   &=2(l-B_0\cos\varphi)\tau/l,\\
 \p_\tau k_\varphi
   &=-\frac n2 D_\varphi^{-n/2-1}
                         \frac{2\tau(l-B_0\cos\varphi)}{l},\\
 \frac{-\tau\p_\tau k_\varphi}{k_\varphi}
   &=\frac{n\tau^2(l-B_0\cos\varphi)}{lD_\varphi}.
\end{align*}
The factor $l-B_0\cos\varphi$ is at least $l-B_0>0$, so
$\p_\tau k_\varphi<0$ for $\tau>0$. To estimate the last quotient,
expand
\begin{align*}
 D_\varphi-(l-B_0)(l-B_0\cos\varphi)
 &=l^2+B_0^2-2lB_0\cos\varphi\\
 &\quad-l^2+lB_0+lB_0\cos\varphi-B_0^2\cos\varphi\\
 &=B_0(l+B_0)(1-\cos\varphi)\ge0 .
\end{align*}
Thus $(l-B_0\cos\varphi)/D_\varphi\le1/(l-B_0)$.
Rationalizing the denominator and using $l^2=A_0^2+\tau^2$ gives
\[
 0\le\frac{-\tau\p_\tau k_\varphi}{n k_\varphi}
 \le\frac{\tau^2}{l(l-B_0)}
 =\frac{l+B_0}{l}\,
   \frac{\tau^2}{A_0^2-B_0^2+\tau^2}
 \le2 .
\]
Here the first factor is at most two since $B_0<l$, and the
second is at most one since $B_0<A_0$. Multiplication by
$n k_\varphi$ and integration against $c_n\dd\varphi/(2\pi)$ give
\eqref{boundP}. In particular, $P$ is even in $\tau$ and
symmetric in $z,w$.

\Step{Horizontal scaling}
Under $(z,w)\mapsto(e^\sigma z,e^\sigma w)$ the quantities
$A_0,B_0$ become $e^{2\sigma}A_0,e^{2\sigma}B_0$. With
$\tau_\sigma=e^{-2\sigma}\tau$ the new $l$ is
\[
 \sqrt{e^{4\sigma}A_0^2+\tau^2}
 =e^{2\sigma}\sqrt{A_0^2+\tau_\sigma^2}.
\]
It follows that $D_\varphi$ becomes $e^{4\sigma}$ times its
value at $(z,w,\tau_\sigma)$. Raising this factor to $-n/2$
gives $e^{-2n\sigma}=e^{-m\sigma}$ and proves \eqref{Kscale}.
Differentiating \eqref{Kscale} first in $\tau$ gives
\begin{align*}
 P(e^\sigma z,e^\sigma w,\tau)
 &=-\tau e^{-m\sigma} e^{-2\sigma}
                    \p_\tau K(z,w,\tau_\sigma)\\
 &=e^{-m\sigma}P(z,w,\tau_\sigma).
\end{align*}
Differentiating \eqref{Kscale} instead in $\sigma$ gives
\begin{align*}
 \frac{\diff}{\diff\sigma}K(e^\sigma z,e^\sigma w,\tau)
 &=-m e^{-m\sigma}K(z,w,\tau_\sigma)
   -2e^{-m\sigma}\tau_\sigma\p_\tau K(z,w,\tau_\sigma)\\
 &=-mK(e^\sigma z,e^\sigma w,\tau)+2P(e^\sigma z,e^\sigma w,\tau).
\end{align*}
This proves \eqref{Kder}. The kernel is strictly positive on
$A_0>B_0$, and \eqref{boundP} yields
\[
 -m\le
 \frac{\diff}{\diff\sigma}\log K(e^\sigma z,e^\sigma w,\tau)
 =-m+2\frac{P(e^\sigma z,e^\sigma w,\tau)}
             {K(e^\sigma z,e^\sigma w,\tau)}
 \le m .
\]
Integrating over the interval with endpoints $0$ and $\sigma$
gives an absolute logarithmic difference at most $m|\sigma|$.
Exponentiating its lower and upper bounds proves \eqref{Kmajor}.
\end{proof}

\begin{lemma}[Central tails]\label{fullK}
For each fixed pair satisfying $A_0>B_0$,
\[
 \lim_{|\tau|\to\infty}|\tau|^n K(z,w,\tau)=c_n .
\]
If $n>1$, then
\begin{equation}\label{integrateP}
 \int_\R P(z,w,\tau)\dd\tau=\int_\R K(z,w,\tau)\dd\tau<\infty.
\end{equation}
For $n=1$, the integral of $K$ on $\R$ is infinite.
\end{lemma}
\begin{proof}
For $\tau\ne0$ the identity for $D_\varphi$ gives
\[
 \left|\frac{D_\varphi}{\tau^2}-1\right|
 \le\frac{A_0^2+B_0^2}{\tau^2}
     +\frac{2B_0}{|\tau|}\sqrt{1+\frac{A_0^2}{\tau^2}} .
\]
The right side tends to zero independently of $\varphi$. For all
sufficiently large $|\tau|$, the ratio $D_\varphi/\tau^2$ lies in
$[1/2,3/2]$. Its power $-n/2$ thus tends uniformly to one.
Multiplying \eqref{Kformula} by $|\tau|^n$ and taking the limit gives
$c_n(2\pi)^{-1}\int_0^{2\pi}1\dd\varphi=c_n$. Hence for some
$R_0=R_0(z,w)$ and $|\tau|\ge R_0$,
\[
 \frac{c_n}{2}|\tau|^{-n}\le K(z,w,\tau)\le 2c_n|\tau|^{-n}.
\]
On $[-R_0,R_0]$ the kernel is continuous. For $n>1$ the integral
of $r^{-n}$ over $[R_0,\infty)$ equals $R_0^{1-n}/(n-1)$.
For $n=1$ its integral over $[R_0,R]$ is $\log(R/R_0)$, which
diverges. This proves the two assertions about $K$.

Suppose $n>1$ and suppress $z,w$ in the notation. By
\eqref{boundP}, $P$ is integrable as well. Since
$(\tau K(\tau))'=K(\tau)-P(\tau)$, evenness of $K$ gives
\[
 \int_{-R}^R P(\tau)\dd\tau
 =\int_{-R}^R K(\tau)\dd\tau-[\tau K(\tau)]_{-R}^R
 =\int_{-R}^R K(\tau)\dd\tau-2RK(R).
\]
The remainder is bounded by $4c_n R^{1-n}$ for $R\ge R_0$.
Taking $R\to\infty$ gives \eqref{integrateP}.
\end{proof}

\section{Stationary averages and the horizontal dilation identity}\label{station}
\subsection{A probability measure on the orbit closure}
Write $U^0=(u^0,v^0)$ for the bounded solution from
Proposition~\ref{reduction}. The central translations and the
closure of its orbit are
\[
 (\tr_\ell U)(z,t)=U(z,t+\ell),\qquad
 \XX=\overline{\{\tr_\ell U^0:\ell\in\R\}}^{\,C^1_{\rm loc}} .
\]
Here $C^1_{\rm loc}$ refers to ordinary derivatives. For example,
for $E_j=\{(z,t):|z|\le j,\ |t|\le j\}$ the metric
\[
 d_{\XX}(U,V)=\sum_{j=1}^{\infty}2^{-j}
             \min\{1,\|U-V\|_{C^1(E_j)}\}
\]
induces this topology. The coefficients of the horizontal vector
fields are independent of $t$. Thus every translate solves the
same system, and the bounds \eqref{decayu}--\eqref{decayv} hold
uniformly along the orbit. By Lemma~\ref{compact} every sequence
of translates has a locally $C^1$ convergent subsequence. If
$U_j\in\XX$, choose a translate at distance less than $1/j$ from
$U_j$. A convergent subsequence of the translates then gives a
convergent subsequence of $U_j$ with limit in $\XX$. This proves
compactness of $\XX$.

If $U_j\to U$ locally in $C^1$ and $\ell_j\to\ell$, then on a
fixed compact set $E$,
\[
 \|\tr_{\ell_j}U_j-\tr_\ell U\|_{C^1(E)}
 \le\|U_j-U\|_{C^1(E')}+
      \|\tr_{\ell_j}U-\tr_\ell U\|_{C^1(E)}.
\]
The compact set $E'$ can be chosen to contain every translate of
$E$ by $\ell_j$ or $\ell$. The first term tends to zero by
convergence on $E'$. The second tends to zero by uniform
continuity of $U$ and its first derivatives there. Thus the
action is jointly continuous. Since $\tr_h\tr_\ell=\tr_{h+\ell}$,
translation takes orbit limits to orbit limits. Its inverse is
$\tr_{-h}$, so $\tr_h\XX=\XX$.

Every member $U=(u,v)\in\XX$ is a nonnegative weak solution.
Indeed on the support of a fixed test function the horizontal
derivatives converge uniformly, and powers of the components
converge uniformly by continuity on their common bounded range.
These facts allow passage to the limit in \eqref{weak}.
Hopf invariance and the bounds \eqref{decayu}--\eqref{decayv}
also pass to the limit pointwise. Lemmas~\ref{compact} and
\ref{potlemma} show that each member is either the zero pair or
a positive smooth pair. For a positive member we apply the
potential representation to that member itself, then average as in
Section~\ref{avker}. This gives \eqref{Krep} without any exchange
of an orbit limit with an integral over an unbounded domain.
Proposition~\ref{ham} gives \eqref{HM} for the same member.
For the zero pair both identities hold with all terms zero.

\begin{lemma}\label{inv}
There is a Borel probability $\law$ on $\XX$ invariant under every
$\tr_h$. For every nonnegative Borel function $\Psi$ on $\XX$,
\[
 \EE\Psi(\tr_h U)=\EE\Psi(U),
\]
where $\EE$ denotes expectation with respect to $\law$.
\end{lemma}
\begin{proof}
For $R>0$ use the time averages of Krylov and Bogoliubov \cite{kb},
\[
 \law_R=\frac1{2R}\int_{-R}^{R}\delta_{\tr_\ell U^0}\dd\ell.
\]
Equivalently, the mass of a Borel set $E\subset\XX$ is
$(2R)^{-1}|\{\ell\in[-R,R]:\tr_\ell U^0\in E\}|$.
Continuity of the orbit map makes the set of times measurable,
and the mass of $\XX$ is one.

For completeness, choose a countable dense family in $C(\XX)$
with the uniform norm, which exists because $\XX$ is compact
and metrizable. The integral of each member of this family against
$\law_R$ is bounded by its uniform norm. Starting from positive
integers $R$ and extracting a diagonal subsequence $R_j\to\infty$
gives convergence for every member of the family. For
$\Psi\in C(\XX)$ and an approximating member $\Psi_0$,
\[
 \left|\int\Psi\dd\law_{R_j}-\int\Psi\dd\law_{R_k}\right|
 \le2\|\Psi-\Psi_0\|_\infty+
   \left|\int\Psi_0\dd\law_{R_j}-\int\Psi_0\dd\law_{R_k}\right|.
\]
First choose $\Psi_0$ to make the first term small, then take $j,k$
large. This proves convergence for every $\Psi$. The limit is a
positive linear functional taking the value one on the constant
function one. By the Riesz representation theorem it is integration
against a Borel probability $\law$.

For any $h\in\R$ and $\Psi\in C(\XX)$, change variables
$\ell'=\ell+h$ to obtain
\begin{align*}
 &\int\Psi\circ\tr_h\dd\law_R-\int\Psi\dd\law_R\\
 &\quad=\frac1{2R}\int_{-R}^{R}
          [\Psi(\tr_{\ell+h}U^0)-\Psi(\tr_\ell U^0)]\dd\ell\\
 &\quad=\frac1{2R}
        \left(\int_{-R+h}^{R+h}-\int_{-R}^{R}\right)
                       \Psi(\tr_\ell U^0)\dd\ell .
\end{align*}
The symmetric difference of the two intervals has length at most
$2|h|$. The absolute value of the last expression is therefore at
most $|h|\|\Psi\|_\infty/R$. Both $\Psi$ and $\Psi\circ\tr_h$
are continuous, so passing to the limit along the same $R_j$
gives $\int\Psi\circ\tr_h\dd\law=\int\Psi\dd\law$. No choice of
subsequence depended on $h$. By uniqueness of the representing
measure, $(\tr_h)_\#\law=\law$ for every $h$. This gives the
identity for indicators, then for nonnegative simple functions,
and finally for all nonnegative Borel functions by monotone
convergence.
\end{proof}

\subsection{The interaction and its two marginals}
The measure $\law$ may assign all its mass to the zero solution.
We keep this possibility throughout. For a sample $U=(u,v)$ write
$f=u^q$ and $g=v^p$. Define
\begin{align*}
 \mass&:=\EE\int_{\R^m\times\R^m\times\R}
       f(z,0)g(w,\tau)K(z,w,\tau)\dvol,\\
 \press&:=\EE\int_{\R^m\times\R^m\times\R}
       f(z,0)g(w,\tau)P(z,w,\tau)\dvol .
\end{align*}
Evaluation of a sample or its first derivatives at a variable
point is jointly continuous in the sample and the point, by
local $C^1$ convergence. Hence the sources are jointly Borel.
The kernels, with the convention in Lemma~\ref{kernel}, are
also Borel. The displayed nonnegative integrals are therefore
defined before any finiteness assertion.

\begin{lemma}[Changing the reference point]\label{anchor}
For a nonnegative jointly measurable expression $B_U(t,t')$
satisfying $B_{\tr_h U}(t,t')=B_U(t+h,t'+h)$, one has
\begin{equation}\label{root}
 \EE\int_\R B_U(0,\tau)\dd\tau
  =\EE\int_\R B_U(\tau,0)\dd\tau .
\end{equation}
Additional integrations in fixed variables are allowed. The
identity also holds for signed expressions if either side with
$|B|$ is finite. In particular,
\begin{equation}\label{margs}
 \mass=\EE C_u(0)=\EE C_v(0)<\infty,\qquad 0\le\press\le m\mass.
\end{equation}
\end{lemma}
\begin{proof}
For each fixed $\tau$, apply Lemma~\ref{inv} to the function
$U\mapsto B_U(0,\tau)$ with $h=-\tau$. The covariance assumption
then gives
\[
 \EE B_U(0,\tau)=\EE B_{\tr_{-\tau}U}(0,\tau)
               =\EE B_U(-\tau,0).
\]
By Tonelli's theorem and the substitution $\sigma=-\tau$,
\begin{align*}
 \EE\int_\R B_U(0,\tau)\dd\tau
 &=\int_\R\EE B_U(-\tau,0)\dd\tau\\
 &=\int_\R\EE B_U(\sigma,0)\dd\sigma
 =\EE\int_\R B_U(\sigma,0)\dd\sigma .
\end{align*}
Tonelli also permits additional integrations. Applying this
identity first to $|B|$ proves that absolute integrability on
either side implies it on both. Applying it to the positive
and negative parts and subtracting gives the signed version.

Take $B_U(t,t')=f(z,t)g(w,t')K(z,w,t-t')$ for fixed $z,w$.
The difference of the two times does not change under
simultaneous translation. At $(0,\tau)$ the kernel is
$K(z,w,-\tau)=K(z,w,\tau)$. Grouping the $w,\tau$ integrals and
using the first identity in \eqref{Krep}, we find
\begin{align*}
 \mass
 &=\EE\intz f(z,0)
     \left(\intz\int_\R K(z,w,0-\tau)g(w,\tau)
                              \dd\tau\dd w\right)\dd z\\
 &=\EE\intz f(z,0)u(z,0)\dd z
 =\EE\intz u(z,0)^{q+1}\dd z=\EE C_u(0).
\end{align*}
To group the $z,\tau$ integrals we first use \eqref{root}.
At $(\tau,0)$ the kernel is $K(z,w,\tau)=K(w,z,0-\tau)$ by
symmetry and evenness. The second identity in \eqref{Krep} gives
\begin{align*}
 \mass
 &=\EE\intz g(w,0)
     \left(\intz\int_\R K(w,z,0-\tau)f(z,\tau)
                              \dd\tau\dd z\right)\dd w\\
 &=\EE\intz g(w,0)v(w,0)\dd w
 =\EE\intz v(w,0)^{p+1}\dd w=\EE C_v(0).
\end{align*}
In both formulas the final integrand is at most $C(1+|z|)^{-d}$
in its horizontal variable, by \eqref{decayu}--\eqref{decayv}
and \eqref{degrees}. Its integral is uniformly bounded since
\[
 \int_0^\infty r^{m-1}(1+r)^{-d}\dd r
 \le\int_0^1 r^{m-1}\dd r+\int_1^\infty r^{m-1-d}\dd r
 =\frac1m+\frac1{d-m}.
\]
Finally, multiplying \eqref{boundP} by $f(z,0)g(w,\tau)\ge0$
and integrating gives $0\le\press\le m\mass$.
\end{proof}

\subsection{Differentiating the interaction}
\begin{proposition}\label{dil}
For any invariant probability on $\XX$,
\begin{equation}\label{exact}
 \press=\frac m2(1-s)\mass=n(1-s)\mass .
\end{equation}
\end{proposition}
\begin{proof}
For the remainder of the proof, integrals with measure $\dvol$
range over $\R^m\times\R^m\times\R$. We vary the two horizontal
variables by the same factor while keeping the central difference
fixed. For $-1\le\ell\le1$ put
\[
 K_\ell(z,w,\tau)=K(e^\ell z,e^\ell w,\tau),\qquad
 F(\ell)=\EE\int f(z,0)g(w,\tau)K_\ell(z,w,\tau)\dvol .
\]
Then $F(0)=\mass$ and $0\le F(\ell)\le e^m\mass<\infty$ by
\eqref{Kmajor} and \eqref{margs}. We compute $F'(0)$ twice.

\Step{Differentiating the kernel}
Put $P_\ell(z,w,\tau)=P(e^\ell z,e^\ell w,\tau)$.
Equations \eqref{Kder} and \eqref{boundP} imply
\[
 -mK_\ell\le \p_\ell K_\ell=-mK_\ell+2P_\ell
                    \le -mK_\ell+2mK_\ell=mK_\ell .
\]
Hence for $0<|\ell|\le1$,
\[
 \left|\frac{K_\ell-K_0}{\ell}\right|
 \le\sup_{|\sigma|\le|\ell|}|\p_\sigma K_\sigma|
 \le m e^m K .
\]
After multiplication by $f(z,0)g(w,\tau)$ the majorant has integral
$m e^m\mass$ including expectation. The exceptional set in
Lemma~\ref{kernel} is common to all $\sigma$. Dominated convergence
in the product measure therefore gives
\begin{equation}\label{d1}
 F'(0)=\EE\int f(z,0)g(w,\tau)(-mK+2P)\dvol
       =-m\mass+2\press .
\end{equation}

\Step{Moving the dilation onto the sources}
Set $z'=e^\ell z$, $w'=e^\ell w$. Then
$\dd z=e^{-m\ell}\dd z'$ and $\dd w=e^{-m\ell}\dd w'$,
whereas $\dd\tau$ is unchanged. Dropping the primes gives
\[
 F(\ell)=\EE\int e^{-2m\ell} f(e^{-\ell}z,0)
                    g(e^{-\ell}w,\tau)K(z,w,\tau)\dvol .
\]
Write $f_\sigma=f(e^{-\sigma}z,0)$ and
$g_\sigma=g(e^{-\sigma}w,\tau)$, and evaluate $(Lf)_\sigma$ and
$(Lg)_\sigma$ at the same respective points. The operator $L$
acts in the horizontal variable of the function to which it is
applied. On each positive sample the chain rule gives
\begin{align*}
 \p_\sigma f_\sigma
 &=-\sum_{j=1}^m e^{-\sigma}z_j
                 (\p_j f)(e^{-\sigma}z,0)=-(Lf)_\sigma,\\
 \p_\sigma g_\sigma
 &=-\sum_{j=1}^m e^{-\sigma}w_j
                 (\p_j g)(e^{-\sigma}w,\tau)=-(Lg)_\sigma.
\end{align*}
For the zero sample the sources are identically zero and so are
these derivatives. Their joint measurability follows, for instance,
by taking pointwise limits of difference quotients. Thus the
ordinary derivative of $\mathcal A_\sigma=e^{-2m\sigma}f_\sigma g_\sigma$
on each sample is
\[
 \p_\sigma \mathcal A_\sigma
 =-e^{-2m\sigma}
  \big[2m f_\sigma g_\sigma+(Lf)_\sigma g_\sigma
                         +f_\sigma(Lg)_\sigma\big].
\]

\Step{Absolute integrability of the derivative}
For this step abbreviate $f=f(z,0)$ and $g=g(w,\tau)$ with the same
convention for $Lf,Lg$. For fixed $\sigma$ substitute
$z=e^\sigma z'$, $w=e^\sigma w'$ in the integral of the absolute
derivative. The factor $e^{2m\sigma}$ from the two volume elements
cancels $e^{-2m\sigma}$ and the kernel becomes $K_\sigma$ after
renaming the variables. Hence
\begin{align*}
 \EE\int K|\p_\sigma \mathcal A_\sigma|\dvol
 &\le\EE\int K_\sigma\big[2mfg+|Lf|g+f|Lg|\big]\dvol\\
 &\le e^m\,J_{\mathrm{err}} ,
\end{align*}
where
\begin{equation}\label{majorants}
 J_{\mathrm{err}}=\EE\int K\big[2mfg+|Lf|g+f|Lg|\big]\dvol .
\end{equation}
The first contribution to $J_{\mathrm{err}}$ is $2m\mass$. To treat
the other two, all the integrands are still nonnegative.
Integrate first in $w,\tau$ for the second contribution to get
\begin{align*}
 \EE\int K|Lf|g\dvol
 &=\EE\intz |Lf(z,0)|
      \left(\intz\int_\R K(z,w,-\tau)g(w,\tau)
                          \dd\tau\dd w\right)\dd z\\
 &=\EE\intz u(z,0)|Lf(z,0)|\dd z\\
 &=q\EE\intz u(z,0)^q |Lu(z,0)|\dd z .
\end{align*}
For the third apply \eqref{root} to
$f(z,t)|Lg(w,t')|K(z,w,t-t')$. Its covariance follows because
$L$ acts only on $w$ in $Lg$. Using $K(z,w,\tau)=K(w,z,-\tau)$
gives
\begin{align*}
 \EE\int K f|Lg|\dvol
 &=\EE\intz |Lg(w,0)|
     \left(\intz\int_\R K(w,z,-\tau)f(z,\tau)
                         \dd\tau\dd z\right)\dd w\\
 &=\EE\intz v(w,0)|Lg(w,0)|\dd w\\
 &=p\EE\intz v(w,0)^p |Lv(w,0)|\dd w .
\end{align*}
The last lines in these two computations use
$u|L(u^q)|=q u^q|Lu|$ and $v|L(v^p)|=p v^p|Lv|$ on positive
samples. Both identities hold on the zero pair by direct evaluation.
In particular, for a sublinear power we never estimate
$u^{q-1}$ or $v^{p-1}$ separately. From Lemma~\ref{decay},
\begin{align*}
 u^q |Lu|&\le C(1+|z|)^{-q\alpha}|z|(1+|z|)^{-\alpha-1}
         \le C(1+|z|)^{-(q+1)\alpha},\\
 v^p |Lv|&\le C(1+|w|)^{-p\beta}|w|(1+|w|)^{-\beta-1}
         \le C(1+|w|)^{-(p+1)\beta}.
\end{align*}
Both decay exponents are $d>m$. The horizontal integrals are
uniformly bounded, proving $J_{\mathrm{err}}<\infty$. In particular this
argument does not require $\int_\R K(z,w,\tau)\dd\tau$ to be
finite when $n=1$.

\Step{Passing from pointwise differentiation to the integral}
The estimate just proved gives
\[
 \int_{-1}^1\EE\int K|\p_\sigma \mathcal A_\sigma|\dvol\dd\sigma
 \le2e^m J_{\mathrm{err}}<\infty .
\]
Use $\mathcal A_\ell-\mathcal A_0=\int_0^\ell\p_\sigma \mathcal A_\sigma\dd\sigma$
pointwise.
Fubini's theorem and the preceding change of variables, now
applied to the signed expression, give
\begin{align*}
 F(\ell)-F(0)
 &=\int_0^\ell \EE\int K\p_\sigma \mathcal A_\sigma\dvol\dd\sigma\\
 &=-\int_0^\ell G(\sigma)\dd\sigma,\\
 G(\sigma)&=\EE\int K_\sigma
                \big[2mfg+(Lf)g+f(Lg)\big]\dvol .
\end{align*}
Since $K_\sigma\to K$ almost everywhere as $\sigma\to0$ and
the absolute integrand in $G(\sigma)$ is bounded by
$e^m K[2mfg+|Lf|g+f|Lg|]$, \eqref{majorants} gives continuity
of $G$ at zero by dominated convergence. For either sign of $\ell$,
\[
 \left|\frac{F(\ell)-F(0)}{\ell}+G(0)\right|
 \le\sup_{|\sigma|\le|\ell|}|G(\sigma)-G(0)|\longrightarrow0 .
\]
The signed version of \eqref{root} is now justified by the absolute
bounds above. Thus
\begin{align*}
 \EE\int K(Lf)g\dvol&=\EE\intz u(z,0)Lf(z,0)\dd z,\\
 \EE\int Kf(Lg)\dvol&=\EE\intz v(w,0)Lg(w,0)\dd w,
\end{align*}
and consequently
\begin{equation}\label{d2}
 F'(0)=-G(0)=-2m\mass-\EE\intz (uLf+vLg)(z,0)\dd z .
\end{equation}

\Step{The source coefficients and the boundary terms}
Recall $a=1/(q+1)$ and $b=1/(p+1)$. On each positive sample,
\begin{align*}
 uLf&=q u^q Lu=\frac{q}{q+1}L(u^{q+1})=(1-a)L(u^{q+1}),\\
 vLg&=p v^p Lv=\frac{p}{p+1}L(v^{p+1})=(1-b)L(v^{p+1}).
\end{align*}
Again all terms vanish on the zero sample. At $t=0$ take
$W=u^{q+1}$ or $W=v^{p+1}$. The preceding decay estimates give
$|W|+|LW|\le C(1+|z|)^{-d}$. For the cutoff $\chi_R$ of
Proposition~\ref{ham}, the vector field $\chi_R Wz$ is compactly
supported. Its divergence is
\[
 \sum_{j=1}^m \p_j(\chi_R W z_j)
   =(L\chi_R)W+\chi_R LW+m\chi_R W .
\]
The integral of the divergence vanishes. Solving for the middle
term gives
\[
 \intz\chi_R LW\dd z
 =-m\intz\chi_R W\dd z-\intz(L\chi_R)W\dd z .
\]
The last term has absolute value at most
\[
 C\int_{R\le|z|\le2R}(1+|z|)^{-d}\dd z
 \le C R^{-d}\,|\{z:|z|\le2R\}|\le C'R^{m-d}\to0 .
\]
The other two integrals converge by dominated convergence.
Thus $\intz LW\dd z=-m\intz W\dd z$ for both choices of $W$.
The absolute bounds are uniform in the sample. Taking expectations
and applying \eqref{margs} yields
\begin{align*}
 \EE\intz uLf\dd z&=-m(1-a)\EE C_u(0)=-m(1-a)\mass,\\
 \EE\intz vLg\dd z&=-m(1-b)\EE C_v(0)=-m(1-b)\mass.
\end{align*}
All terms here are evaluated at $t=0$. Substitution into
\eqref{d2} gives
\begin{align*}
 F'(0)
 &=-2m\mass+m(1-a)\mass+m(1-b)\mass\\
 &=m(-2+1-a+1-b)\mass=-m(a+b)\mass=-ms\mass .
\end{align*}
Comparing with \eqref{d1} shows
$-m\mass+2\press=-ms\mass$. Rearranging gives
$2\press=m(1-s)\mass$. Since $m=2n$, this is \eqref{exact}.
\end{proof}

\section{Pressure from central superlevel intervals}\label{pressuresection}
We prove the lower pressure inequality stated in the proof chain. The comparison of
intervals is related to \cite[Section~4]{oai} and
\cite[Lemma~4.1]{mit26}. Here we need the comparison for a
stationary family on $\R$. We first work on a single rectangle.
We then sum over complete rectangles and pass to an average per unit
central length. Finally, the potential representations recover the
two endpoint terms. We will treat the layers that fill a whole
central line separately.

\subsection{The inequality on one rectangle}
Fix $z,w$ with $A_0>B_0$ as in Lemma~\ref{kernel}. In this subsection
we suppress the horizontal variables and write
\[
 K(\tau)=K(z,w,\tau),\qquad P(\tau)=-\tau K'(\tau).
\]
Let $I=(a_-,a_+)$ and $I'=(b_-,b_+)$ be bounded nonempty intervals.
Set
\[
 l_1=a_+-a_-,\quad l_2=b_+-b_-,\quad
 c_1=(a_++a_-)/2,\quad c_2=(b_++b_-)/2 .
\]
For $(t,t')\in I\times I'$ define
\begin{align}
 K_1(t,t')&=\tfrac12\big[K(a_--t')+K(a_+-t')\big],\notag\\
 K_2(t,t')&=\tfrac12\big[K(t-b_-)+K(t-b_+)\big].\label{endK}
\end{align}
Thus $K_1$ is independent of $t$ on each horizontal segment of the
rectangle and $K_2$ is independent of $t'$ on each vertical segment.

\begin{lemma}[Interval comparison]\label{rect}
With $K=K(t-t')$ and $P=P(t-t')$ in the integrals, one has
\begin{equation}\label{rectineq}
 \iint_{I\times I'}(P+K_1+K_2)\dd t\dd t'
 \ \ge\ 2\iint_{I\times I'} K\dd t\dd t'.
\end{equation}
\end{lemma}
\begin{proof}
The kernel is smooth on the compact set of differences of points
in the two closed intervals. For fixed $t'$ the product rule gives
\[
 \p_t\big[(t-c_1)K(t-t')\big]
   =K(t-t')+(t-c_1)\p_t K(t-t').
\]
Since $a_+-c_1=l_1/2$ and $a_--c_1=-l_1/2$, integration in $t$
and subtraction of the integral of $K$ yield
\begin{align*}
 \int_I(t-c_1)\p_t K(t-t')\dd t
 &=\big[(t-c_1)K(t-t')\big]_{a_-}^{a_+}
                       -\int_I K(t-t')\dd t\\
 &=\tfrac{l_1}{2}\big[K(a_+-t')+K(a_--t')\big]
                       -\int_I K(t-t')\dd t\\
 &=l_1K_1(t,t')-\int_I K(t-t')\dd t
   =\int_I(K_1-K)\dd t .
\end{align*}
In the other variable we have
\[
 \p_{t'}\big[(t'-c_2)K(t-t')\big]
  = K(t-t')+(t'-c_2)\p_{t'}K(t-t').
\]
Using $b_+-c_2=l_2/2$ and $b_--c_2=-l_2/2$ gives
\begin{align*}
 \int_{I'}(t'-c_2)\p_{t'}K(t-t')\dd t'
 &=\big[(t'-c_2)K(t-t')\big]_{b_-}^{b_+}
                        -\int_{I'} K(t-t')\dd t'\\
 &=\tfrac{l_2}{2}\big[K(t-b_+)+K(t-b_-)\big]
                        -\int_{I'}K(t-t')\dd t'\\
 &=l_2K_2(t,t')-\int_{I'}K(t-t')\dd t'
   =\int_{I'}(K_2-K)\dd t'.
\end{align*}
Integrate the first identity over $t'\in I'$ and the second over
$t\in I$. In their sum the two differentiated terms are
\begin{align*}
 (t-c_1)\p_t K+(t'-c_2)\p_{t'} K
 &=\big[(t-c_1)-(t'-c_2)\big]K'(t-t')\\
 &=(t-t')K'(t-t')-(c_1-c_2)K'(t-t')\\
 &=-P(t-t')-(c_1-c_2)K'(t-t').
\end{align*}
Here the minus sign in the first line follows from
$\p_{t'}(t-t')=-1$. Moving the integral of $-P$ to the other side
gives the exact identity
\begin{equation}\label{gain}
 \iint_{I\times I'}(P+K_1+K_2-2K)\dd t\dd t'
 =-(c_1-c_2)\iint_{I\times I'} K'(t-t')\dd t\dd t'.
\end{equation}

To determine the sign, define for $d_0\in\R$
\[
 W(d_0)=\int_{-l_1/2}^{l_1/2}\int_{-l_2/2}^{l_2/2}
             K(d_0+x-y)\dd y\dd x .
\]
For $d_0$ in any compact interval, $K'$ is bounded on the full range
of the arguments in this integral. We may therefore differentiate
under the integral sign. Substitution of $x=t-c_1$ and $y=t'-c_2$
then gives
\[
 W'(c_1-c_2)
 =\int_{-l_1/2}^{l_1/2}\int_{-l_2/2}^{l_2/2}
    K'(c_1-c_2+x-y)\dd y\dd x
 =\iint_{I\times I'}K'(t-t')\dd t\dd t'.
\]
For a continuous function $k$ that is even and nonincreasing on
$[0,\infty)$ and for $l>0$, set
\[
 k_l(x)=\int_{-l}^{l}k(x-y)\dd y=\int_{x-l}^{x+l}k(s')\dd s'.
\]
In the first expression change $y$ to $-y$ and use evenness to get
$k_l(-x)=k_l(x)$. Differentiation of the second expression gives
\[
 k_l'(x)=k(x+l)-k(x-l)=k(|x+l|)-k(|x-l|)\le0
 \qquad(x>0),
\]
since $(x+l)^2-(x-l)^2=4xl>0$. Lemma~\ref{kernel} allows us to
use this observation first for $k=K$ and $l=l_2/2$.
For the remaining integration in $x$ put $x=-s'$ to obtain
\[
 W(d_0)=\int_{-l_1/2}^{l_1/2}K_{l_2/2}(d_0-s')\dd s'.
\]
Here the subscript $l_2/2$ denotes the integration operation just
defined. Applying the observation to this function with $l=l_1/2$
shows that $W$ is even and nonincreasing on $[0,\infty)$.
Thus $W'(d_0)\le0$ for $d_0>0$ and $W'(d_0)\ge0$ for $d_0<0$.
If $d_0=0$ the factor $d_0$ vanishes. In all three cases
$-d_0W'(d_0)\ge0$. Taking $d_0=c_1-c_2$ in \eqref{gain} proves
\eqref{rectineq}.
\end{proof}

\subsection{Level sets and measurability}
Fix a stationary probability $\law$ on $\XX$. For $\lambda,\eta>0$
define the level measures
\[
 \dd\nu_q(\lambda)=q\lambda^{q-1}\dd\lambda,\qquad
 \dd\nu_p(\eta)=p\eta^{p-1}\dd\eta .
\]
They are locally finite even at the lower endpoint, because
$\nu_q((0,L))=L^q$ and $\nu_p((0,L))=L^p$ for $L>0$.
For fixed $z,w$ and a sample $U=(u,v)$ write
\[
 A_\lambda=\{t\in\R:u(z,t)>\lambda\},\qquad
 B_\eta=\{t'\in\R:v(w,t')>\eta\}.
\]
They are open by continuity. Each is a disjoint union of at most
countably many open intervals, since distinct components contain
distinct rational points. We write $I_U(t)$ for the component of
$A_\lambda$ containing $t$ and $I'_U(t')$ for the component of
$B_\eta$ containing $t'$ when they exist. We often omit the
subscript $U$ and suppress $z,w,\lambda,\eta$. Put
\[
 \Theta_U(t,t')=\ind_{A_\lambda}(t)\ind_{B_\eta}(t').
\]
Expressions involving a missing component are set to zero.
The identity
\[
 \int_0^\infty\ind_{A_\lambda}(t)\dd\nu_q(\lambda)
 =\int_0^{u(z,t)}q\lambda^{q-1}\dd\lambda
 =u(z,t)^q=f(z,t)
\]
also holds for $u(z,t)=0$. Likewise
\[
 \int_0^\infty\ind_{B_\eta}(t')\dd\nu_p(\eta)
 =\int_0^{v(w,t')}p\eta^{p-1}\dd\eta
 =v(w,t')^p=g(w,t').
\]
Multiplication and Tonelli's theorem give
\begin{equation}\label{layerproduct}
 f(z,t)g(w,t')
 =\int_{(0,\infty)^2}\Theta_U(t,t')
             \dd\nu_q(\lambda)\dd\nu_p(\eta).
\end{equation}

\begin{lemma}\label{rays}
The endpoints of the components containing specified points are
measurable extended real functions of the sample, points and levels.
For almost every $(U,z,w,\lambda,\eta)$ with respect to
$\law\otimes\dd z\otimes\dd w\otimes\nu_q\otimes\nu_p$, every
component of either open set is bounded or is the whole line.
\end{lemma}
\begin{proof}
For $t\in A_\lambda$ write
\[
 d_\pm(t)=\sup\left\{r\in\mathbb Q:r>0,\quad
       \min_{0\le s'\le r}u(z,t\pm s')>\lambda\right\}.
\]
If the entire closed segment lies in $A_\lambda$, its minimum is
strictly above $\lambda$ by compactness. Conversely the displayed
condition places this connected segment inside the component of $t$.
Taking suprema over rational radii therefore gives
\[
 I_U(t)=\big(t-d_-(t),\,t+d_+(t)\big),
\]
including the possibility of an infinite endpoint. For $t$ outside
the open set use the convention $\sup\varnothing=0$ for these
nonnegative radii. The evaluation $(U,z,t)\mapsto u(z,t)$ is
continuous in the topology of local $C^1$ convergence and the
usual point topology. For each rational $r>0$,
\[
 \min_{0\le s'\le r}u(z,t\pm s')
 =\inf_{s'\in\mathbb Q\cap[0,r]}u(z,t\pm s').
\]
The infimum, the comparison with $\lambda$ and the supremum defining
$d_\pm$ are measurable by countable operations. Applying the same
formulas with $v,w,t',\eta$ gives the two endpoints of $I'_U(t')$.

Fix $z,\lambda$. At most one component of $A_\lambda$ can have the
form $(c,\infty)$ with $c$ finite, since two such intervals would
overlap. For a fixed enumeration of $\mathbb Q$, consider the first
rational point in $A_\lambda$ whose component has finite left endpoint
and infinite right endpoint. This point exists exactly when there
is a component of the indicated form. The event and its finite
endpoint $c$ on that event are measurable by the countable
construction above. Define a finite Borel measure by
\[
 \mu_+(D)=\law\{A_\lambda\text{ has a component }(c,\infty),
                          \ c\in D\},\qquad D\subset\R\text{ Borel}.
\]
Under $U\mapsto\tr_hU$ the whole open set becomes $A_\lambda-h$,
so this endpoint becomes $c-h$. Stationarity gives
\[
 \mu_+(D)=\law\{c\text{ exists and }c-h\in D\}=\mu_+(D+h).
\]
In particular, for every integer $N\ge1$,
\[
 (2N+1)\mu_+([0,1))
   =\sum_{k=-N}^{N}\mu_+([k,k+1))
   =\mu_+([-N,N+1))\le1 .
\]
Letting $N\to\infty$ shows that the unit interval has zero mass.
The integer translates cover $\R$, hence $\mu_+(\R)=0$.
For a component $(-\infty,c)$ its finite right endpoint also shifts
to $c-h$. The measure defined using this right endpoint satisfies
the same estimate and has zero total mass. For $B_\eta$ the two
endpoint events are obtained using the rational points of $B_\eta$
and translate in exactly the same way. Thus at each fixed
$(z,w,\lambda,\eta)$ the union of all four events has probability
zero. Joint measurability and Tonelli's theorem applied to its
indicator give the assertion in the product measure. In particular,
the exceptional event concerns entire components, independently of
which central point will later be fixed.
\end{proof}

\begin{remark}[Measurability and order of integration]\label{layermeasure}
The endpoint maps in Lemma~\ref{rays} are Borel functions of
$(U,z,t,\lambda)$ and $(U,w,t',\eta)$. Consequently the four
indicators for bounded and whole-line components are jointly Borel on
\[
\mathbb X\times\mathbb R^m\times\mathbb R^m\times(0,\infty)^2
\times\mathbb R^2.
\]
Every layer integral before endpoint subtraction is nonnegative, so
Tonelli's theorem and monotone convergence apply without an
integrability assumption. Endpoint terms are subtracted only after the
finite bounds in \eqref{h1} and \eqref{h2} have been established. Later
signed uses of the anchor identity are justified by the corresponding
absolute estimates.
\end{remark}

\subsection{From complete intervals to a mean per unit length}
For a nonnegative measurable expression $D_U(t,t')$ that may also
depend on $z,w,\lambda,\eta$, put
\begin{align*}
 I_1(D)&:=\int_{\R^m\times\R^m}\int_{(0,\infty)^2}
 \EE\left[\int_{\R}\Theta_U(0,\tau)
 \ind_{\{I_U(0),I'_U(\tau)\text{ bounded}\}}
 D_U(0,\tau)\dd\tau\right]\\
  &\qquad\dd\nu_q(\lambda)\dd\nu_p(\eta)\dd z\dd w,\\
 I_2(D)&:=\int_{\R^m\times\R^m}\int_{(0,\infty)^2}
 \EE\left[\int_{\R}\Theta_U(0,\tau)
 \ind_{\{I_U(0)\text{ bounded},\ I'_U(\tau)=\R\}}
 D_U(0,\tau)\dd\tau\right]\\
  &\qquad\dd\nu_q(\lambda)\dd\nu_p(\eta)\dd z\dd w,\\
 I_3(D)&:=\int_{\R^m\times\R^m}\int_{(0,\infty)^2}
 \EE\left[\int_{\R}\Theta_U(0,\tau)
 \ind_{\{I_U(0)=\R,\ I'_U(\tau)\text{ bounded}\}}
 D_U(0,\tau)\dd\tau\right]\\
  &\qquad\dd\nu_q(\lambda)\dd\nu_p(\eta)\dd z\dd w,\\
 I_4(D)&:=\int_{\R^m\times\R^m}\int_{(0,\infty)^2}
 \EE\left[\int_{\R}\Theta_U(0,\tau)
 \ind_{\{I_U(0)=\R,\ I'_U(\tau)=\R\}}
 D_U(0,\tau)\dd\tau\right]\\
  &\qquad\dd\nu_q(\lambda)\dd\nu_p(\eta)\dd z\dd w .
\end{align*}
We omit the null set $A_0=B_0$ from the horizontal integration.
The symbols $I_1,I_2,I_3,I_4$ denote scalar layer integrals and are
distinct from the interval-valued sets $I_U$ and $I'_U$.
Lemma~\ref{rays} gives the disjoint decomposition. Since $K$ and $P$
are even in the central variable, \eqref{layerproduct} and the four
definitions above give
\begin{equation}\label{fourtypes}
 \mass=\sum_{i=1}^4 I_i(K),\qquad
 \press=\sum_{i=1}^4 I_i(P).
\end{equation}
Use the first expression in \eqref{endK} whenever the first
component is bounded and set $K_1=0$ otherwise. Use the second
expression whenever the second component is bounded and set
$K_2=0$ otherwise. Lemma~\ref{rays} proves measurability of these
functions by composition with the kernel on finite endpoints. Set
\[
 H_1=I_1(K_1)+I_2(K_1),\qquad
 H_2=I_1(K_2)+I_3(K_2),\qquad
 \mass_{\infty\infty}=I_4(K).
\]
The quantities $H_1,H_2$ can for now take values in $[0,\infty]$.
Their finiteness will follow from evaluating the potentials at the
endpoints.

For later use we check the translation rule before fixing the
reference point. The open sets translate by $-h$, giving
\[
 I_{\tr_hU}(t)=I_U(t+h)-h,\qquad
 I'_{\tr_hU}(t')=I'_U(t'+h)-h .
\]
This preserves both types. If $a_\pm$ are the finite endpoints
of $I_U(t+h)$, the two differences in $K_1$ for $\tr_h U$ are
$(a_\pm-h)-t'=a_\pm-(t'+h)$. For the endpoints $b_\pm$ of
$I'_U(t'+h)$ the corresponding differences in $K_2$ become
$t-(b_\pm-h)=(t+h)-b_\pm$. Since
$(t+h)-(t'+h)=t-t'$, each of $K,P,K_1,K_2$ satisfies
\[
 \Theta_{\tr_hU}(t,t')D_{\tr_hU}(t,t')
   =\Theta_U(t+h,t'+h)D_U(t+h,t'+h).
\]
This equality also holds after inserting any of the type indicators.
Lemma~\ref{anchor} consequently allows us to replace the inner
expectation in the four definitions above by
\[
 \EE\int_\R\Theta_U(\tau,0)D_U(\tau,0)\dd\tau .
\]
The same substitution holds in each term of \eqref{fourtypes}.

\begin{lemma}[Averaging complete rectangles]\label{avrect}
One has
\begin{equation}\label{ff}
 I_1(P)+I_1(K_1)
           +I_1(K_2)\ge 2I_1(K).
\end{equation}
\end{lemma}
\begin{proof}
Fix $z,w,\lambda,\eta$ and let $R>0$. For each sample sum
\eqref{rectineq} over component pairs $I,I'$ with both intervals
contained in $[-R,R]$. We retain their original endpoints.
Cutting an interval at $\pm R$ could replace a true level endpoint by
a point where the solution is strictly above the level. This would
prevent the endpoint evaluation below.

For each $D\in\{P,K_1,K_2,K\}$ the rectangles in this sum are
disjoint, and their union is described by $\Theta_U=1$ together
with the containment condition. The expected sum of their
$D$-integrals divided by $2R$ is therefore
\begin{equation}\label{window}
 A_R(D)=\frac1{2R}\EE\int_{\R^2}\Theta_U(t,t')D_U(t,t')
       \ind_{\{I_U(t),\,I'_U(t')\subset[-R,R]\}}\dd t\dd t' .
\end{equation}
Indeed the containment condition is measurable by comparison of
the component endpoints with $\pm R$. Countable additivity applies
to each nonnegative integral. For this fixed horizontal pair all
four functions on the selected rectangles are bounded by
$(1+m)\max_{|\tau|\le2R}K(z,w,\tau)$ by \eqref{boundP} and
\eqref{endK}. The area of their union is at most $4R^2$. Taking
expectations in the summed inequality gives
\begin{equation}\label{windowcompare}
 A_R(P)+A_R(K_1)+A_R(K_2)\ge2A_R(K).
\end{equation}

In \eqref{window} set $t=x$, $t'=x+\tau$. The absolute Jacobian
is $1$ since the two rows of the derivative are $(1,0)$ and
$(1,1)$. For $V=\tr_xU$ we have
\begin{align*}
 \Theta_U(x,x+\tau)D_U(x,x+\tau)&=\Theta_V(0,\tau)D_V(0,\tau),\\
 I_U(x)&=I_V(0)+x,\qquad
 I'_U(x+\tau)=I'_V(\tau)+x .
\end{align*}
For each fixed $x$, the law of $V$ equals the law of $U$.
Consequently, denoting by $C_R(U,x,\tau)$ the event
\[
 I_U(0)+x\subset[-R,R],\qquad I'_U(\tau)+x\subset[-R,R],
\]
we obtain by Tonelli's theorem
\begin{align*}
 A_R(D)
 &=\frac1{2R}\int_\R\int_\R
 \EE\!\left[\Theta_U(0,\tau)D_U(0,\tau)
                 \ind_{C_R(U,x,\tau)}\right]\dd\tau\dd x\\
 &=\EE\int_\R \Theta_U(0,\tau)D_U(0,\tau)
      \left(\frac1{2R}\int_{\R}\ind_{C_R(U,x,\tau)}\dd x\right)\dd\tau\\
 &=\EE\int_\R \Theta_U(0,\tau)D_U(0,\tau)
          \omega_R\big(I_U(0),I'_U(\tau)\big)\dd\tau ,
\end{align*}
where the last line defines the weight $\omega_R$ on the component
pair. Its value off $\{\Theta_U=1\}$ may be set to zero.

For bounded $I,I'$ write $a_0=\inf(I\cup I')$ and
$b_0=\sup(I\cup I')$. The two translated intervals fit inside the
window exactly when $a_0+x\ge-R$ and $b_0+x\le R$. The set of
allowable $x$ thus has length $\big((R-b_0)-(-R-a_0)\big)_+$.
It follows that
\[
 \omega_R(I,I')
  =\frac{(2R-(b_0-a_0))_+}{2R}
  =\left(1-\frac{\diam(I\cup I')}{2R}\right)_+ .
\]
For an unbounded component no translation fits into the window,
and the weight is zero for every $R$. Hence on $\{\Theta_U=1\}$,
\[
 0\le\omega_R(I,I')\uparrow
        \ind_{\{I,I'\text{ both bounded}\}}\qquad (R\to\infty).
\]
Integrating over the previously fixed parameters and applying
monotone convergence gives
\[
 \lim_{R\to\infty}
 \int_{\R^m\times\R^m}\int_{(0,\infty)^2}
       A_R(D)\dd\nu_q(\lambda)\dd\nu_p(\eta)\dd z\dd w
   =I_1(D).
\]
Applying this limit separately to the four nonnegative terms
in \eqref{windowcompare} proves \eqref{ff}. No upper bound on
component lengths or their separation is needed.
\end{proof}

\subsection{Whole-line layers}
\begin{lemma}\label{infinite}
With the convention on $K_1,K_2$ above, we have
\begin{equation}\label{overall}
 \press+H_1+H_2+\mass_{\infty\infty}\ge 2\mass .
\end{equation}
\end{lemma}
\begin{proof}
Suppose first that $n>1$. For the horizontal pairs with $A_0>B_0$
put
\[
 \widehat K(z,w)=\int_\R K(z,w,\tau)\dd\tau .
\]
Lemma~\ref{fullK} gives $\int_\R P(z,w,\tau)\dd\tau
=\widehat K(z,w)<\infty$. Fix a sample, the horizontal points
and both levels, and suppress $z,w$ in the kernels.

\Step{A bounded first interval and a whole second line}
Fix the first point at $0$. The conditions that $0$ belongs to a
bounded first component and that $B_\eta=\R$ are independent of
$\tau$. When they hold, let $a_\pm$ be the endpoints of $I_U(0)$.
Then $K_2=0$ and $\Theta_U(0,\tau)=1$ for all $\tau$. By the
substitutions $s'=-\tau$ and $s'=a_\pm-\tau$ we have
\begin{align*}
 \int_\R K(-\tau)\dd\tau
 &=\widehat K(z,w),\qquad
 \int_\R P(-\tau)\dd\tau=\widehat K(z,w),\\
 \int_\R K_1(0,\tau)\dd\tau
 &=\tfrac12\int_\R K(a_--\tau)\dd\tau
      +\tfrac12\int_\R K(a_+-\tau)\dd\tau\\
 &=\tfrac12\widehat K(z,w)+\tfrac12\widehat K(z,w)
   =\widehat K(z,w).
\end{align*}
If either condition fails, all the restricted integrals vanish.
Thus after integrating in the other variables,
\[
 I_2(P+K_1+K_2)=2I_2(K).
\]

\Step{A whole first line and a bounded second interval}
Use \eqref{root} with the type indicator to put the second point
at $0$. Now $A_\lambda=\R$ and $I'_U(0)$ is bounded on the selected
event. Its endpoints $b_\pm$ are fixed as the first point varies.
In this case $K_1=0$ and
\begin{align*}
 \int_\R P(\tau)\dd\tau&=\int_\R K(\tau)\dd\tau=\widehat K(z,w),\\
 \int_\R K_2(\tau,0)\dd\tau
 &=\tfrac12\int_\R K(\tau-b_-)\dd\tau
   +\tfrac12\int_\R K(\tau-b_+)\dd\tau
 =\widehat K(z,w).
\end{align*}
It follows that
$I_3(P+K_1+K_2)=2I_3(K)$.

\Step{Two whole lines}
Both endpoint kernels vanish. Since the two level conditions
are independent of the integration variable, \eqref{integrateP} gives
\[
 I_4(P+K_1+K_2)=I_4(P)
        =I_4(K)=\mass_{\infty\infty}.
\]
Adding the three contributions to \eqref{ff} and using
\eqref{fourtypes} gives
\begin{align*}
 \press+H_1+H_2
 &\ge 2I_1(K)+2I_2(K)
       +2I_3(K)+\mass_{\infty\infty}\\
 &=2\big(\mass-\mass_{\infty\infty}\big)+\mass_{\infty\infty}
   =2\mass-\mass_{\infty\infty}.
\end{align*}
The subtraction here is legitimate since
$0\le\mass_{\infty\infty}\le\mass<\infty$ by \eqref{margs}.
This proves \eqref{overall} when $n>1$.

\Step{The case $n=1$}
For each sample let
\[
 u_*(z)=\inf_{t\in\R}u(z,t),\qquad
 v_*(w)=\inf_{t'\in\R}v(w,t').
\]
These functions are jointly measurable in the sample and horizontal
point since the infima can be taken over rational central coordinates.
For $w\ne0$, the pair $(0,w)$ has $A_0=|w|^2>B_0=0$.
The kernel in \eqref{Krep} then has infinite central integral by
Lemma~\ref{fullK}. If $v_*(w)>0$, the inequality
$g(w,t')\ge v_*(w)^p$ implies
\[
 \int_{\R} K(0,w,-t')g(w,t')\dd t'
 \ge v_*(w)^p\int_{-L}^{L}K(0,w,-t')\dd t'\longrightarrow\infty
 \qquad(L\to\infty).
\]
If such $w$ formed a set of positive measure, integration in $w$
would give $u(0,0)=\infty$ by \eqref{Krep}. Hence $v_*=0$ almost
everywhere. In the representation
\[
 v(0,0)=\intz\int_\R K(0,z,-t)f(z,t)\dd t\dd z,
\]
the lower bound $f(z,t)\ge u_*(z)^q$ gives the same divergence
for any $z\ne0$ with $u_*(z)>0$. Thus $u_*=0$ almost everywhere.
A whole first line at a positive level would imply
$u_*(z)\ge\lambda>0$, and a whole second line would imply
$v_*(w)\ge\eta>0$. Both types are therefore negligible by Tonelli's
theorem. All terms with a whole-line component vanish, and
\eqref{ff} gives \eqref{overall} directly.
\end{proof}

\subsection{Recovery of the endpoint values}
\begin{proposition}[Central pressure bound]\label{pressure}
For every stationary probability on $\XX$,
\begin{equation}\label{lower}
 \press\ge s\mass+(1-s)\mass_{\infty\infty}\ge s\mass.
\end{equation}
\end{proposition}
\begin{proof}
Use the preceding definitions of $u_*,v_*$ in all dimensions
and set
\[
 U_*=\EE\intz u_*(z)^{q+1}\dd z,\qquad
 V_*=\EE\intz v_*(w)^{p+1}\dd w .
\]
As $0\le u_*(z)\le u(z,0)$ and $0\le v_*(w)\le v(w,0)$,
\eqref{margs} gives $0\le U_*,V_*\le\mass<\infty$.

\Step{The first pair of endpoints}
Let $E_1$ be the event that $0\in A_\lambda$ and $I_U(0)$ is
bounded. This event depends only on $U,z,\lambda$. On $E_1$
write $I_U(0)=(a_-,a_+)$. Approaching either endpoint from
inside the interval gives $u(z,a_\pm)\ge\lambda$ by continuity.
If the value were strictly larger than $\lambda$, a neighborhood
of the endpoint would be contained in $A_\lambda$ and would extend
the component beyond that endpoint. Hence
\[
 u(z,a_-)=u(z,a_+)=\lambda.
\]
Both bounded and whole-line second components occur in $H_1$.
In the definition of $I_1(K_1)$ the only dependence on $\eta$ is therefore
the condition $v(w,\tau)>\eta$. Using Tonelli's theorem and
performing that level integration gives
\begin{align*}
 H_1
 &=\EE\intz\int_0^\infty \ind_{E_1}
       \left(\intz\int_\R K_1(0,\tau)
                \int_0^\infty \ind_{\{v(w,\tau)>\eta\}}
                   \dd\nu_p(\eta)\dd\tau\dd w\right)
                  \dd\nu_q(\lambda)\dd z\\
 &=\EE\intz\int_0^\infty \ind_{E_1}
       \left(\intz\int_\R K_1(0,\tau)g(w,\tau)\dd\tau\dd w\right)
                  \dd\nu_q(\lambda)\dd z .
\end{align*}
In these expressions the endpoint average is evaluated by its
formula for the first component alone, independently of any second
level. Off $E_1$ we take it to be zero. On $E_1$ the numbers $a_\pm$
remain fixed as $w,\tau$ vary. Thus \eqref{Krep} at $(z,a_\pm)$
yields
\begin{align*}
 \intz\int_\R K_1(0,\tau)g(w,\tau)\dd\tau\dd w
 &=\tfrac12\sum_{\sigma\in\{-,+\}}
     \intz\int_\R K(z,w,a_\sigma-\tau)g(w,\tau)\dd\tau\dd w\\
 &=\tfrac12\big[u(z,a_-)+u(z,a_+)\big]=\lambda .
\end{align*}
For $\lambda<u_*(z)$ the first open set is all of $\R$.
For $\lambda>u_*(z)$ there is a point at which $u(z,t)<\lambda$,
so the open set is not all of $\R$. In addition, $0\in A_\lambda$
exactly when $\lambda<u(z,0)$. Lemma~\ref{rays} rules out a
one-sided unbounded component except on a null set in
$(U,z,\lambda)$. The single remaining level $\lambda=u_*(z)$ has
zero $\nu_q$-measure for every $U,z$, regardless of whether the
infimum is attained. Thus $\ind_{E_1}$ agrees almost everywhere
with $\ind_{\{u_*(z)<\lambda<u(z,0)\}}$, and
\begin{align}
 H_1
 &=\EE\intz\int_{u_*(z)}^{u(z,0)}
                 \lambda q\lambda^{q-1}\dd\lambda\dd z\notag\\
 &=\EE\intz\left[\frac{q}{q+1}\lambda^{q+1}
                    \right]_{u_*(z)}^{u(z,0)}\dd z\notag\\
 &=\frac{q}{q+1}\left(\EE\intz u(z,0)^{q+1}\dd z-U_*\right)
   =(1-a)(\mass-U_*).\label{h1}
\end{align}
Here $a=1/(q+1)$ and the first marginal in \eqref{margs} was used.

\Step{The second pair of endpoints}
First use \eqref{root} to fix the second point at $0$. Let $E_2$
be the event that $0\in B_\eta$ and $I'_U(0)$ is bounded.
On $E_2$ let $I'_U(0)=(b_-,b_+)$. Interior limits imply
$v(w,b_\pm)\ge\eta$. Strict inequality would put each such
endpoint in the open set and extend the component. Thus
$v(w,b_-)=v(w,b_+)=\eta$. The numbers $b_\pm$ depend only on $U,w,\eta$. Integrate the first level in the form
\[
 \int_0^\infty\ind_{\{u(z,\tau)>\lambda\}}\dd\nu_q(\lambda)
 =f(z,\tau)
\]
to obtain
\[
 H_2=\EE\intz\int_0^\infty\ind_{E_2}
       \left(\intz\int_\R K_2(\tau,0)f(z,\tau)\dd\tau\dd z\right)
                \dd\nu_p(\eta)\dd w .
\]
For each $\sigma\in\{-,+\}$ we have
\[
 K(z,w,\tau-b_\sigma)=K(w,z,\tau-b_\sigma)
                      =K(w,z,b_\sigma-\tau)
\]
by symmetry and evenness. Therefore, on $E_2$,
\begin{align*}
 \intz\int_\R K_2(\tau,0)f(z,\tau)\dd\tau\dd z
 &=\tfrac12\sum_{\sigma\in\{-,+\}}
      \intz\int_\R K(w,z,b_\sigma-\tau)f(z,\tau)\dd\tau\dd z\\
 &=\tfrac12\big[v(w,b_-)+v(w,b_+)\big]=\eta .
\end{align*}
Below $v_*(w)$ the second level occupies the whole line, above
$v_*(w)$ it misses some point, and at or above $v(w,0)$ it misses
the reference point. Using Lemma~\ref{rays} and discarding the
single level $v_*(w)$ as before gives
\begin{align}
 H_2
 &=\EE\intz\int_{v_*(w)}^{v(w,0)}
               \eta p\eta^{p-1}\dd\eta\dd w\notag\\
 &=\EE\intz\left[\frac{p}{p+1}\eta^{p+1}
                    \right]_{v_*(w)}^{v(w,0)}\dd w\notag\\
 &=\frac{p}{p+1}\left(\EE\intz v(w,0)^{p+1}\dd w-V_*\right)
   =(1-b)(\mass-V_*),\label{h2}
\end{align}
where $b=1/(p+1)$ and we used the second marginal in \eqref{margs}.
In particular both $H_1$ and $H_2$ are finite.

\Step{The mass of two whole lines}
For $n>1$, at fixed $U,z,w$ the two whole-line conditions are,
up to their single boundary levels, $\lambda<u_*(z)$ and
$\eta<v_*(w)$. They are independent of the difference variable.
Their level measures are
\[
 \int_0^{u_*(z)}q\lambda^{q-1}\dd\lambda=u_*(z)^q,\qquad
 \int_0^{v_*(w)}p\eta^{p-1}\dd\eta=v_*(w)^p .
\]
Using these equalities in the definition of $I_4$ and then integrating
in the difference variable gives
\begin{equation}\label{ii}
 \mass_{\infty\infty}
 =\EE\int_{\R^m\times\R^m}u_*(z)^q v_*(w)^p
                      \widehat K(z,w)\dd z\dd w .
\end{equation}
For a fixed sample and each $t$, \eqref{Krep} implies
\begin{align*}
 u(z,t)
 &=\intz\int_\R K(z,w,t-t')v(w,t')^p\dd t'\dd w\\
 &\ge\intz v_*(w)^p\left(\int_\R K(z,w,t-t')\dd t'\right)\dd w\\
 &=\intz\widehat K(z,w)v_*(w)^p\dd w .
\end{align*}
The last expression is independent of $t$ by the change of variable
$\tau=t-t'$. The excluded horizontal set is null in $w$ for each
fixed $z$. Taking the infimum over $t$ preserves this lower bound.
For the other component we obtain, for each $t'$,
\begin{align*}
 v(w,t')&=\intz\int_\R K(w,z,t'-t)u(z,t)^q\dd t\dd z\\
 &\ge\intz u_*(z)^q\left(\int_\R K(w,z,t'-t)\dd t\right)\dd z
   =\intz\widehat K(z,w)u_*(z)^q\dd z .
\end{align*}
This time take the infimum over $t'$. Multiplying the two resulting
bounds by $u_*(z)^q$ and $v_*(w)^p$ respectively gives
\begin{align*}
 U_*&\ge\EE\intz u_*(z)^q
        \left(\intz\widehat K(z,w)v_*(w)^p\dd w\right)\dd z
      =\mass_{\infty\infty},\\
 V_*&\ge\EE\intz v_*(w)^p
        \left(\intz\widehat K(z,w)u_*(z)^q\dd z\right)\dd w
      =\mass_{\infty\infty}.
\end{align*}
Both equalities follow from Tonelli's theorem and \eqref{ii}.
For $n=1$ the proof of Lemma~\ref{infinite} gives
$U_*=V_*=\mass_{\infty\infty}=0$ directly.

\Step{Combining the coefficients}
All terms in \eqref{overall} are now finite. Substituting
\eqref{h1} and \eqref{h2}, we find
\begin{align*}
 \press
 &\ge 2\mass-H_1-H_2-\mass_{\infty\infty}\\
 &=2\mass-(1-a)(\mass-U_*)-(1-b)(\mass-V_*)
                               -\mass_{\infty\infty}\\
 &=\big[2-(1-a)-(1-b)\big]\mass
            +(1-a)U_*+(1-b)V_*-\mass_{\infty\infty}\\
 &=s\mass+(1-a)U_*+(1-b)V_*-\mass_{\infty\infty}.
\end{align*}
The coefficients $1-a=q/(q+1)$ and $1-b=p/(p+1)$ are positive.
The two bounds on $U_*,V_*$ therefore imply
\begin{align*}
 \press
 &\ge s\mass+\big[(1-a)+(1-b)-1\big]\mass_{\infty\infty}\\
 &=s\mass+(1-s)\mass_{\infty\infty}.
\end{align*}
Finally, by \eqref{degrees},
\[
 1-s=\frac{(q+1)(p+1)-(p+1)-(q+1)}{(q+1)(p+1)}
     =\frac{pq-1}{(q+1)(p+1)}>0
\]
in the range under consideration. This proves \eqref{lower}.
\end{proof}

The preceding proposition gives the lower pressure estimate, while the
horizontal dilation identity in Proposition~\ref{dil} gives the exact
pressure value. The next lemma records the algebraic gluing step
separately. In particular, the subtraction of the common pressure term
and the recombination of the coefficients are completed here, before the
proof of the main theorem begins.

\begin{lemma}[Pressure gap and vanishing interaction]\label{pressuregap}
Let \(\law\) be a stationary probability on \(\XX\), and let
\(\mass\), \(\press\), and \(\mass_{\infty\infty}\) be the quantities
defined in Sections~\ref{station} and~\ref{pressuresection}. Then
\[
 0\ge \frac{\gamma}{2}\,\mass
       +(1-s)\mass_{\infty\infty}\ge0.
\]
Consequently,
\[
 \mass=0,
 \qquad \mass_{\infty\infty}=0.
\]
\end{lemma}
\begin{proof}
The marginal identities \eqref{margs} and the uniform slice bounds imply
\[
 0\le\mass
 =\EE\intz u(z,0)^{q+1}\,\dd z
 =\EE\intz v(w,0)^{p+1}\,\dd w<\infty .
\]
The layer definition gives
\(0\le\mass_{\infty\infty}\le\mass\). Hence all terms below
are finite. Proposition~\ref{dil} and Proposition~\ref{pressure} give
\[
 n(1-s)\mass=\press
 \ge s\mass+(1-s)\mass_{\infty\infty}.
\]
Subtracting the common term \(n(1-s)\mass\) from the two sides gives
\[
 0\ge \bigl[s-n(1-s)\bigr]\mass
       +(1-s)\mass_{\infty\infty}.
\]
The coefficient is recombined as
\begin{align*}
 s-n(1-s)
 &=s-n+ns=(n+1)s-n \\
 &=\frac12\bigl((2n+2)s-2n\bigr)
 =\frac12(Qs-m)=\frac{\gamma}{2}.
\end{align*}
Therefore
\[
 0\ge \frac{\gamma}{2}\mass
       +(1-s)\mass_{\infty\infty}\ge0.
\]
Since \(\gamma>0\) and \(1-s>0\), both nonnegative terms vanish.
\end{proof}

\section{Two identities on horizontal slices}\label{slices}
Fix the bounded positive Hopf-invariant solution of
Proposition~\ref{reduction}. By Lemma~\ref{compact} it is smooth.
Since $\p_\theta R_\theta z|_{\theta=0}=Jz$, the two invariance
identities imply
\begin{align*}
 0&=\left.\frac{\diff}{\diff\theta}u(R_\theta z,t)\right|_{\theta=0}
     =Jz\cdot\nabla_z u(z,t),\\
 0&=\left.\frac{\diff}{\diff\theta}v(R_\theta z,t)\right|_{\theta=0}
     =Jz\cdot\nabla_z v(z,t).
\end{align*}
The coefficients of $Jz\cdot\nabla_z$ are independent of $t$.
Differentiating in $t$ gives $Jz\cdot\nabla_z u_t=0$ and
$Jz\cdot\nabla_z v_t=0$. Inserting these relations into \eqref{op}
eliminates the mixed derivatives in both equations. With
\[
 h(z)=4|z|^2,\qquad L=z\cdot\nabla_z=\sum_{i=1}^m z_i\p_{z_i},
\]
we obtain
\begin{equation}\label{gr}
 h u_{tt}=-\Delta_z u-v^p,\qquad
 h v_{tt}=-\Delta_z v-u^q .
\end{equation}
The identities hold at $z=0$ as well, since we keep $h$ multiplying
the central second derivatives throughout.

All integrals with respect to $z$ below are over $\R^m$ at fixed
$t$. Use the constants in \eqref{pars} and define
\begin{align}
 A(t)&=\intz h u_t v_t\dd z,&
 B(t)&=\intz\nabla_z u\cdot\nabla_z v\dd z,\notag\\
 C_u(t)&=\intz u^{q+1}\dd z,&
 C_v(t)&=\intz v^{p+1}\dd z,\label{ABC}\\
 \pot(t)&=a C_u(t)+b C_v(t),&
 H(t)&=A(t)-B(t)+\pot(t).\notag
\end{align}
We shall use one further combination of slice integrals. Put
\begin{align}
 N(t)&=\intz h(v_t Lu+u_t Lv)\dd z,\notag\\
 D_u(t)&=\intz h u v_t\dd z,\qquad
 D_v(t)=\intz h v u_t\dd z,\label{N}\\
 \lambda&=Qa-\gamma/2,\qquad \mu=Qb-\gamma/2,\qquad
 \mom=N+\lambda D_u+\mu D_v .\notag
\end{align}
The role of $\lambda$ and $\mu$ is to make the two nonlinear
terms in $\mom'+2H$ have the same coefficient.

\begin{proposition}\label{ham}
All the quantities in \eqref{ABC} and \eqref{N} are bounded and
continuous on $\R$. The functions $H,\mom$ are continuously
differentiable, and
\begin{equation}\label{HM}
 H'=0,\qquad
 \mom'=\frac{\gamma}{2}(C_u+C_v)-2H .
\end{equation}
\end{proposition}

\begin{proof}
\Step{Integrability of the slice integrals}
Write $r=|z|$ and $\langle r\rangle=1+r$. From
\eqref{decayu}--\eqref{decayv},
\begin{align*}
 |Lu|&\le r|\nabla_z u|\le Cr\langle r\rangle^{-\alpha-1}
      \le C\langle r\rangle^{-\alpha},\\
 |Lv|&\le r|\nabla_z v|\le Cr\langle r\rangle^{-\beta-1}
      \le C\langle r\rangle^{-\beta}.
\end{align*}
Use $h\le4\langle r\rangle^2$ and $d=\alpha+\beta+2
=\alpha(q+1)=\beta(p+1)$ to get
\begin{align*}
 h|u_t v_t|&\le C\langle r\rangle^{2-\alpha-2-\beta-2}
              =C\langle r\rangle^{-d},\\
 |\nabla_z u|\,|\nabla_z v|
 &\le C\langle r\rangle^{-\alpha-1-\beta-1}
              =C\langle r\rangle^{-d},\\
 u^{q+1}+v^{p+1}
 &\le C\big(\langle r\rangle^{-\alpha(q+1)}
               +\langle r\rangle^{-\beta(p+1)}\big)
              \le C'\langle r\rangle^{-d},\\
 h|v_t|(|Lu|+u)
 &\le C\langle r\rangle^{2-\beta-2-\alpha}
              =C\langle r\rangle^{2-d},\\
 h|u_t|(|Lv|+v)
 &\le C\langle r\rangle^{2-\alpha-2-\beta}
              =C\langle r\rangle^{2-d}.
\end{align*}
For $k>m$ and $R\ge1$, polar coordinates give
\[
 \int_{|z|>R}\langle r\rangle^{-k}\dd z
 \le |S^{m-1}|\int_R^\infty r^{m-1-k}\dd r
 =\frac{|S^{m-1}|}{k-m}R^{m-k}.
\]
Since $d>m+2$ by \eqref{degrees}, both $k=d$ and $k=d-2$ are
admissible. The integrands are uniformly bounded on $|z|\le1$.
All the integrals in \eqref{ABC} and \eqref{N} thus converge
absolutely with bounds independent of $t$. For $t_j\to t$, the
integrands converge pointwise by smoothness. The same majorants
give continuity by dominated convergence.

\Step{Truncation before differentiation}
Choose $\chi\in C_c^\infty(\R^m)$ with $0\le\chi\le1$,
$\chi=1$ on $|z|\le1$ and $\chi=0$ on $|z|\ge2$. Put
$\chi_R(z)=\chi(z/R)$ for $R\ge1$. A subscript $R$ on a slice
integral means insertion of $\chi_R$ in its integrand.
For example,
\[
 A_R(t)=\intz\chi_R h u_t v_t\dd z,\qquad
 H_R(t)=A_R(t)-B_R(t)+aC_{u,R}(t)+bC_{v,R}(t).
\]
Here $B_R(t)$ denotes the truncated integral defining $B(t)$.
The derivatives of $\chi_R$ are supported on
$\mathcal A_R=\{z:R\le|z|\le2R\}$. The chain rule yields
\[
 |\nabla_z\chi_R(z)|\le R^{-1}\|\nabla_z\chi\|_\infty,\qquad
 |L\chi_R(z)|\le 2\|\nabla_z\chi\|_\infty
\]
on this annulus of volume at most $CR^m$. The tail bounds just
proved show that for all $t$,
\begin{align*}
 |A_R-A|+|B_R-B|+|C_{u,R}-C_u|+|C_{v,R}-C_v|
 &\le CR^{m-d},\\
 |N_R-N|+|D_{u,R}-D_u|+|D_{v,R}-D_v|
 &\le CR^{m+2-d}.
\end{align*}
At fixed $R$ we may differentiate under the integrals on every
compact time interval, since all derivatives are continuous on
the product of that interval with $\supp\chi_R$.

\Step{The derivative of the truncated Hamiltonian}
As $\p_t h=0$, the product rule and \eqref{gr} give
\begin{align*}
 A_R'
 &=\intz\chi_R\big[(h u_{tt})v_t+(h v_{tt})u_t\big]\dd z\\
 &=-\intz\chi_R\big[(\Delta_z u)v_t+(\Delta_z v)u_t\big]\dd z
   -\intz\chi_R(v^p v_t+u^q u_t)\dd z.
\end{align*}
Integration by parts with the compactly supported factors
$\chi_Rv_t$ and $\chi_Ru_t$ gives
\begin{align*}
 -\intz\chi_R v_t\Delta_z u\dd z
 &=\intz\chi_R\nabla_z v_t\cdot\nabla_z u\dd z
   +\intz v_t\nabla_z\chi_R\cdot\nabla_z u\dd z,\\
 -\intz\chi_R u_t\Delta_z v\dd z
 &=\intz\chi_R\nabla_z u_t\cdot\nabla_z v\dd z
   +\intz u_t\nabla_z\chi_R\cdot\nabla_z v\dd z .
\end{align*}
The first terms on the right sum to $B_R'$ since
$\p_t(\nabla_z u\cdot\nabla_z v)
=\nabla_z u_t\cdot\nabla_z v+\nabla_z u\cdot\nabla_z v_t$.
Also,
\begin{align*}
 \pot_R'
 &=\intz\chi_R\big[a(q+1)u^q u_t+b(p+1)v^p v_t\big]\dd z\\
 &=\intz\chi_R(u^q u_t+v^p v_t)\dd z .
\end{align*}
Combining these equalities yields
\[
 H_R'=A_R'-B_R'+\pot_R'=E_{H,R},\qquad
 E_{H,R}=\intz\nabla_z\chi_R\cdot(v_t\nabla_z u+u_t\nabla_z v)\dd z .
\]
On $\mathcal A_R$, the two products in the last integrand have
orders $R^{-\beta-2}R^{-\alpha-1}$ and
$R^{-\alpha-2}R^{-\beta-1}$. Therefore
\begin{align*}
 |E_{H,R}|
 &\le CR^m R^{-1}\big(R^{-\beta-2}R^{-\alpha-1}
                       +R^{-\alpha-2}R^{-\beta-1}\big)\\
 &\le C'R^{m-\alpha-\beta-4}=C'R^{m-d-2}.
\end{align*}

\Step{The derivatives of the two lower-order integrals}
For $D_{u,R}$ we insert the equation for $h v_{tt}$. Expanding
$\nabla_z(\chi_R u)=\chi_R\nabla_z u+u\nabla_z\chi_R$ gives
\begin{align*}
 D_{u,R}'
 &=\intz\chi_R h(u_t v_t+u v_{tt})\dd z\\
 &=A_R-\intz\chi_R u\Delta_z v\dd z-\intz\chi_R u^{q+1}\dd z\\
 &=A_R+\intz\nabla_z(\chi_R u)\cdot\nabla_z v\dd z-C_{u,R}\\
 &=A_R+B_R-C_{u,R}+E_{u,R},\\
 E_{u,R}&=\intz u\nabla_z\chi_R\cdot\nabla_z v\dd z .
\end{align*}
For $D_{v,R}$ use the equation for $h u_{tt}$ and expand
$\nabla_z(\chi_R v)=\chi_R\nabla_z v+v\nabla_z\chi_R$. This yields
\begin{align*}
 D_{v,R}'
 &=\intz\chi_R h(v_tu_t+v u_{tt})\dd z\\
 &=A_R-\intz\chi_R v\Delta_z u\dd z-\intz\chi_R v^{p+1}\dd z\\
 &=A_R+\intz\nabla_z(\chi_R v)\cdot\nabla_z u\dd z-C_{v,R}\\
 &=A_R+B_R-C_{v,R}+E_{v,R},\\
 E_{v,R}&=\intz v\nabla_z\chi_R\cdot\nabla_z u\dd z .
\end{align*}
The error bounds are
\begin{align*}
 |E_{u,R}|&\le CR^m R^{-\alpha}R^{-1}R^{-\beta-1}=CR^{m-d},\\
 |E_{v,R}|&\le CR^m R^{-\beta}R^{-1}R^{-\alpha-1}=CR^{m-d}.
\end{align*}

\Step{Decomposition of the horizontal dilation integral}
For the next calculation put
\[
 b_0=\nabla_z u\cdot\nabla_z v,\quad
 V_0=au^{q+1}+bv^{p+1},\quad a_0=u_t v_t .
\]
The operators $L$ and $\p_t$ commute. Differentiating $N_R$ and
substituting \eqref{gr} gives
\begin{align*}
 N_R'
 &=\intz\chi_R\big[(h v_{tt})Lu+(h u_{tt})Lv\big]\dd z\\
 &\quad+\intz\chi_R h(v_t Lu_t+u_t Lv_t)\dd z\\
 &=J_1+J_2+J_3,
\end{align*}
where by the chain rule $LV_0=u^qLu+v^pLv$ and by the product
rule $La_0=v_t Lu_t+u_t Lv_t$. Consequently
\begin{align*}
 J_1&=-\intz\chi_R\big[(\Delta_z v)Lu+(\Delta_z u)Lv\big]\dd z,\\
 J_2&=-\intz\chi_R(u^qLu+v^pLv)\dd z=-\intz\chi_R LV_0\dd z,\\
 J_3&=\intz\chi_R h La_0\dd z .
\end{align*}
For smooth $\phi,\psi$ with $\phi$ compactly supported, the
identity
\[
 \operatorname{div}_z(z\phi\psi)
 =m\phi\psi+(L\phi)\psi+\phi L\psi
\]
integrates to zero. Thus
\begin{equation}\label{adjointL}
 \intz\phi L\psi\dd z=-\intz(m\phi+L\phi)\psi\dd z .
\end{equation}

\Step{Expansion of the Laplacian terms}
Integration by parts in $J_1$ gives
\begin{align*}
 J_1
 &=\intz\big[\nabla_z v\cdot\nabla_z(\chi_R Lu)
             +\nabla_z u\cdot\nabla_z(\chi_R Lv)\big]\dd z\\
 &=\intz\chi_R\big[\nabla_z v\cdot\nabla_z(Lu)
             +\nabla_z u\cdot\nabla_z(Lv)\big]\dd z\\
 &\quad+\intz\nabla_z\chi_R\cdot(Lu\,\nabla_z v+Lv\,\nabla_z u)\dd z .
\end{align*}
Writing $\p_i=\p_{z_i}$, we compute
\[
 \p_i(Lu)=\sum_{j=1}^m\p_i(z_j\p_j u)
 =\sum_{j=1}^m(\delta_{ij}\p_j u+z_j\p_j\p_i u)
 =\p_i u+L(\p_i u).
\]
Using $\p_i(Lv)=\p_i v+L(\p_i v)$ as well, we find
\begin{align*}
 \nabla_z v\cdot\nabla_z(Lu)+\nabla_z u\cdot\nabla_z(Lv)
 &=2b_0+\sum_{i=1}^m
    \big[(\p_i v)L(\p_i u)+(\p_i u)L(\p_i v)\big]\\
 &=2b_0+L\left(\sum_{i=1}^m\p_i u\,\p_i v\right)
 =2b_0+Lb_0 .
\end{align*}
By \eqref{adjointL},
\[
 \intz\chi_R(2b_0+Lb_0)\dd z
 =2B_R-mB_R-\intz(L\chi_R)b_0\dd z.
\]
Thus $J_1=(2-m)B_R+E_{1,R}$, where
\[
 E_{1,R}=-\intz(L\chi_R)b_0\dd z+
 \intz\nabla_z\chi_R\cdot(Lu\,\nabla_z v+Lv\,\nabla_z u)\dd z .
\]

\Step{Expansion of the potential and central terms}
Applying \eqref{adjointL} with $\phi=\chi_R$, $\psi=V_0$ gives
\[
 J_2=\intz(m\chi_R+L\chi_R)V_0\dd z
     =m\pot_R+E_{2,R},\qquad
 E_{2,R}=\intz (L\chi_R)V_0\dd z .
\]
For $J_3$ take $\phi=\chi_R h$ and $\psi=a_0$. The weight $h$
is homogeneous of degree two, as one sees directly from
$Lh=\sum_i z_i(8z_i)=8|z|^2=2h$. Hence
\begin{align*}
 J_3
 &=-\intz\big[m\chi_R h+L(\chi_R h)\big]a_0\dd z\\
 &=-\intz\big[m\chi_R h+hL\chi_R+\chi_R Lh\big]a_0\dd z\\
 &=-(m+2)A_R+E_{3,R},\qquad
 E_{3,R}=-\intz h(L\chi_R)a_0\dd z .
\end{align*}
The terms with $L\chi_R$ in $E_{1,R},E_{2,R},E_{3,R}$ are bounded
in absolute value by
\[
 C\int_{\mathcal A_R}(|b_0|+|V_0|+h|a_0|)\dd z
 \le CR^m R^{-d}.
\]
The other term in $E_{1,R}$ is bounded in absolute value by
\[
 CR^m R^{-1}\big(R^{-\alpha}R^{-\beta-1}
                   +R^{-\beta}R^{-\alpha-1}\big)
 \le C'R^{m-d}.
\]
Combining the three expansions, we have obtained
\begin{align*}
 N_R'&=(2-m)B_R+m\pot_R-(m+2)A_R+E_{N,R},\\
 E_{N,R}&=E_{1,R}+E_{2,R}+E_{3,R},\qquad |E_{N,R}|\le CR^{m-d}.
\end{align*}

\Step{Passage to the full slices}
For any $t_1<t_2$, integration of the four differentiated identities
gives
\begin{align*}
 H_R(t_2)-H_R(t_1)&=\int_{t_1}^{t_2} E_{H,R}\dd t,\\
 D_{u,R}(t_2)-D_{u,R}(t_1)
 &=\int_{t_1}^{t_2}(A_R+B_R-C_{u,R}+E_{u,R})\dd t,\\
 D_{v,R}(t_2)-D_{v,R}(t_1)
 &=\int_{t_1}^{t_2}(A_R+B_R-C_{v,R}+E_{v,R})\dd t,\\
 N_R(t_2)-N_R(t_1)
 &=\int_{t_1}^{t_2}\big[(2-m)B_R+m\pot_R-(m+2)A_R+E_{N,R}\big]\dd t .
\end{align*}
The sum of the absolute values of the integrated errors is at most
$C(t_2-t_1)(R^{m-d-2}+R^{m-d})$, which tends to zero since $d>m+2$.
The other terms converge uniformly by the tail estimates. We obtain
\begin{align*}
 H(t_2)-H(t_1)&=0,\\
 D_u(t_2)-D_u(t_1)&=\int_{t_1}^{t_2}(A+B-C_u)\dd t,\\
 D_v(t_2)-D_v(t_1)&=\int_{t_1}^{t_2}(A+B-C_v)\dd t,\\
 N(t_2)-N(t_1)&=\int_{t_1}^{t_2}\big[(2-m)B+m\pot-(m+2)A\big]\dd t.
\end{align*}
All integrands here are continuous. By the fundamental theorem of
calculus, $H,D_u,D_v,N$ are continuously differentiable and
\begin{align*}
 H'&=0,& N'&=(2-m)B+m\pot-(m+2)A,\\
 D_u'&=A+B-C_u,& D_v'&=A+B-C_v .
\end{align*}

\Step{Choice of the coefficients}
For arbitrary constants $\lambda,\mu$, substituting the last four
identities and using $\pot=aC_u+bC_v$ gives
\begin{align*}
 \mom'
 &=N'+\lambda D_u'+\mu D_v'\\
 &=(2-m)B+m\pot-(m+2)A\\
 &\quad+\lambda(A+B-C_u)+\mu(A+B-C_v)\\
 &=(\lambda+\mu-m-2)A+(2-m+\lambda+\mu)B\\
 &\quad+(ma-\lambda)C_u+(mb-\mu)C_v .
\end{align*}
Adding $2H=2A-2B+2aC_u+2bC_v$ and using $Q=m+2$ yields
\[
 \mom'+2H
 =(\lambda+\mu-m)(A+B)+(Qa-\lambda)C_u+(Qb-\mu)C_v .
\]
To remove $A+B$ we require $\lambda+\mu=m$. To give both nonlinear
terms the same coefficient $\kappa$, we require
$\lambda=Qa-\kappa$ and $\mu=Qb-\kappa$. Adding these equations
forces
\[
 m=Q(a+b)-2\kappa=Qs-2\kappa,\qquad
 \kappa=\frac{Qs-m}{2}=\frac{\gamma}{2}.
\]
This is exactly the choice of $\lambda,\mu$ in \eqref{N}. We conclude
that $\mom'+2H=(\gamma/2)(C_u+C_v)$, which together with $H'=0$
proves \eqref{HM}.
\end{proof}

\begin{lemma}[Continuity of slice functionals]\label{slicecont}
For \(U=(u,v)\in\XX\), define
\[
 S_U(t)=\intz\bigl(u(z,t)^{q+1}+v(z,t)^{p+1}\bigr)\,\dd z .
\]
The maps
\begin{equation}\label{contslice}
 U\longmapsto S_U(0),\qquad
 U\longmapsto H_U(0),\qquad
 U\longmapsto\mom_U(0)
\end{equation}
are continuous on \(\XX\). Moreover,
\[
 S_U(0)=0\quad\Longleftrightarrow\quad U=\mathbf 0.
\]
\end{lemma}
\begin{proof}
If \(U_j\to U\) in \(\XX\), then on every compact set
\(\{|z|\le R,\ t=0\}\) the two components and their first ordinary
derivatives converge uniformly. Each integrand defining
\(S_U(0)\), \(H_U(0)\), and \(\mom_U(0)\) is a finite sum of products
of these functions, the continuous powers \(u^{q+1}\), \(v^{p+1}\),
and fixed polynomial coefficients in \(z\). Thus the integrals over
\(\{|z|\le R\}\) converge.

It remains to control the tails uniformly in \(U\in\XX\). Lemma~\ref{decay}
and Proposition~\ref{ham} give, for \(r=|z|\ge R\ge1\),
\[
 |\text{integrand of }S_U(0)|+|\text{integrand of }H_U(0)|
 \le C r^{-d},
\]
and
\[
 |\text{integrand of }\mom_U(0)|\le C r^{2-d}.
\]
Consequently, since \(d>m+2\),
\begin{align*}
 \int_{|z|>R}r^{-d}\,\dd z
 &\le |S^{m-1}|\int_R^\infty r^{m-1-d}\,\dd r
 =\frac{|S^{m-1}|}{d-m}R^{m-d},\\
 \int_{|z|>R}r^{2-d}\,\dd z
 &\le |S^{m-1}|\int_R^\infty r^{m+1-d}\,\dd r
 =\frac{|S^{m-1}|}{d-m-2}R^{m+2-d}.
\end{align*}
Both quantities tend to zero uniformly as \(R\to\infty\). First let
\(j\to\infty\) on a fixed ball and then let \(R\to\infty\). This proves
the continuity of the three maps.

It remains to identify their zero slice. If \(U\ne\mathbf0\), then
Lemma~\ref{potlemma} implies that both components are strictly positive.
In particular \(u(0,0)>0\). By continuity there is an \(r_0>0\) such that
\(u(z,0)\ge u(0,0)/2\) for \(|z|<r_0\). Hence
\[
 S_U(0)\ge\int_{|z|<r_0}u(z,0)^{q+1}\,\dd z
 \ge |\{z:|z|<r_0\}|\bigl(u(0,0)/2\bigr)^{q+1}>0.
\]
Therefore \(S_U(0)=0\) is equivalent to \(U=\mathbf0\).
\end{proof}

\section{Proof of Theorem~\ref{main}}\label{endproof}
\begin{proof}
\Step{Reduction to a bounded pair with the standard symmetry}
Suppose that $(\widetilde u,\widetilde v)$ is a positive entire
solution as in Theorem~\ref{main}. Lemma~\ref{low} excludes
$pq\le1$. Hence $pq>1$, and by \eqref{degrees}
\[
 0<1-s=\frac{pq-1}{(p+1)(q+1)},\qquad
 \gamma=Qs-m>0,\qquad d=\frac{2}{1-s}>m+2 .
\]
For the conjugated action \eqref{shiftdef}, compose both components
with the explicit translation $\xi\mapsto\zeta^{-1}\circ\xi$ as in Section~\ref{prelim}. The prescribed
component is now invariant under every $\rot_\theta$. The weak
equations give the same invariance for the other component. For
example, if the first component is invariant, the first equation
gives equality of the two $p$th powers of the second component,
hence equality of that component and its rotation. If the second
component is invariant, the second equation gives equality of the
two $q$th powers of the first component. Both components are smooth
by Lemma~\ref{compact} and positive by hypothesis.

Apply Proposition~\ref{reduction} to this pair. It provides a
bounded positive solution $U^0=(u^0,v^0)$ invariant under the
standard action, with no boundedness hypothesis on the given
solution. It suffices to contradict the existence of $U^0$. By
Lemma~\ref{decay} all translates $\tr_\ell U^0$ satisfy the same
bounds \eqref{decayu}--\eqref{decayv}. Form their compact closure
$\XX$ as in Section~\ref{station}. Fix the invariant probability
$\law$ given by Lemma~\ref{inv}.

\Step{The pressure gap}
The algebraic pressure comparison has already been completed in
Lemma~\ref{pressuregap}. Therefore
\[
 \mass=0,
 \qquad \mass_{\infty\infty}=0.
\]

\Step{The support of the invariant probability}
By \eqref{margs} and Lemma~\ref{pressuregap},
\[
 \EE S_U(0)=\EE C_u(0)+\EE C_v(0)=2\mass=0 .
\]
For each integer $k\ge1$ the set $\{U:S_U(0)\ge1/k\}$ is closed,
and its probability is at most $k\EE S_U(0)=0$. The union of these
sets is $\{U:S_U(0)>0\}$. Hence $S_U(0)=0$ almost surely.
By Lemma~\ref{slicecont}, $S_U(0)=0$ characterizes the zero pair
$\mathbf 0=(0,0)$ within $\XX$. As the set where $S_U(0)=0$
has probability one, it is nonempty. We conclude that
\begin{equation}\label{zerostate}
 \mathbf 0\in\XX,\qquad \law=\delta_{\mathbf 0}.
\end{equation}

\Step{Determination of the Hamiltonian of the original bounded pair}
The measure in \eqref{zerostate} describes an average of translates.
The orbit starting at $U^0$ may still contain nonzero functions.
To transfer information back to that orbit we use the first identity
in \eqref{HM}. For every $t,\ell\in\R$, central translation commutes
with $\nabla_z$, $\p_t$ and $L=z\cdot\nabla_z$. The coefficients
$h(z)$ and $z$ in the slice integrals are unchanged. For example,
\[
 A_{\tr_\ell U^0}(t)
 =\intz h(z)u_t^0(z,t+\ell)v_t^0(z,t+\ell)\dd z
 =A_{U^0}(t+\ell).
\]
The identical substitution into the other integrands in
\eqref{ABC} and \eqref{N} gives
\begin{equation}\label{translatevalues}
 S_{\tr_\ell U^0}(0)=S_{U^0}(\ell),\quad
 H_{\tr_\ell U^0}(0)=H_{U^0}(\ell),\quad
 \mom_{\tr_\ell U^0}(0)=\mom_{U^0}(\ell).
\end{equation}
Since $H'_{U^0}=0$,
$H_{U^0}(\ell)-H_{U^0}(0)=\int_0^\ell H'_{U^0}(t)\dd t=0$.
By the definition of the closure and \eqref{zerostate} there are
$\ell_j\in\R$ with $\tr_{\ell_j}U^0\to\mathbf 0$ in $\XX$.
Applying \eqref{contslice} to the Hamiltonian gives
\[
 H_{U^0}(0)=\lim_{j\to\infty}H_{U^0}(\ell_j)
 =\lim_{j\to\infty}H_{\tr_{\ell_j}U^0}(0)
 =H_{\mathbf 0}(0)=0 .
\]
It follows that $H_{U^0}(t)=0$ for every $t\in\R$.

\Step{Integrability along the central line}
For the rest of the proof set $S=S_{U^0}$ and $\mom=\mom_{U^0}$.
The second identity of \eqref{HM} now reads
\[
 \mom'(t)=\frac{\gamma}{2}S(t)-2H_{U^0}(t)
          =\frac{\gamma}{2}S(t)\ge0.
\]
The fundamental theorem of calculus gives
\begin{equation}\label{mono}
 \mom(t_2)-\mom(t_1)
 =\int_{t_1}^{t_2}\mom'(t)\dd t
 =\frac{\gamma}{2}\int_{t_1}^{t_2}S(t)\dd t
 \qquad(t_1<t_2).
\end{equation}
In particular $\mom$ is nondecreasing. Its uniform bound follows
from Proposition~\ref{ham}, independently of the length of the
time interval. For $R>0$ this gives
\begin{align*}
 0\le\int_{-R}^{R}S(t)\dd t
 &=\frac2\gamma\big(\mom(R)-\mom(-R)\big)\\
 &\le\frac2\gamma\big(|\mom(R)|+|\mom(-R)|\big)
 \le\frac4\gamma\|\mom\|_{L^\infty(\R)} .
\end{align*}
Since $S\ge0$, monotone convergence as $R\to\infty$ yields
$\int_\R S(t)\dd t<\infty$.

\Step{The limits at both ends}
For each integer $j\ge1$ choose minima of the continuous function
$S$ on the two compact intervals $[j,j+1]$ and $[-j-1,-j]$.
Denote their locations by $t_j^+$ and $t_j^-$, respectively.
Both intervals have length one, so
\begin{align*}
 0\le S(t_j^+)
 &\le\int_j^{j+1} S(t)\dd t
 \le\int_j^\infty S(t)\dd t\longrightarrow0,\\
 0\le S(t_j^-)
 &\le\int_{-j-1}^{-j} S(t)\dd t
 \le\int_{-\infty}^{-j}S(t)\dd t\longrightarrow0 .
\end{align*}
Also $t_j^+\to+\infty$ and $t_j^-\to-\infty$. By compactness of
$\XX\times\XX$ we can pass to a common subsequence such that
\[
 \tr_{t_j^+}U^0\longrightarrow U^+,\qquad
 \tr_{t_j^-}U^0\longrightarrow U^- \qquad\text{in }\XX .
\]
Using \eqref{contslice} and \eqref{translatevalues} first for $S$
gives
\[
 S_{U^+}(0)=\lim_j S(t_j^+)=0,\qquad
 S_{U^-}(0)=\lim_j S(t_j^-)=0 .
\]
We proved above that a member of $\XX$ with zero slice integral is
the zero pair. Hence $U^+=U^-=\mathbf 0$. Applying the same
continuity and translation formulas to $\mom$ gives
\begin{align*}
 \lim_j\mom(t_j^+)
 &=\lim_j\mom_{\tr_{t_j^+}U^0}(0)=\mom_{U^+}(0)=0,\\
 \lim_j\mom(t_j^-)
 &=\lim_j\mom_{\tr_{t_j^-}U^0}(0)=\mom_{U^-}(0)=0 .
\end{align*}

\Step{Contradiction}
Fix any $t\in\R$. For all large $j$ one has $t_j^-<t<t_j^+$.
Monotonicity implies
$\mom(t_j^-)\le\mom(t)\le\mom(t_j^+)$. Passing to the limit
gives $0\le\mom(t)\le0$, so $\mom$ vanishes on $\R$.
By \eqref{mono},
\[
 \int_{t_1}^{t_2} S(t)\dd t
 =\frac2\gamma\big(\mom(t_2)-\mom(t_1)\big)=0
 \qquad\text{for every }t_1<t_2 .
\]
If $S(t_0)>0$ at some time, continuity would give an interval of
positive length containing $t_0$ on which $S\ge S(t_0)/2$, contrary
to the last equality. Thus $S(t)=0$ for all $t$.
In particular $S_{U^0}(0)=0$, whereas $u^0(0,0)>0$ implies
$S_{U^0}(0)>0$ by the horizontal ball estimate above. This
contradiction proves Theorem~\ref{main}.
\end{proof}

\section*{Declarations}

\noindent\textbf{Funding}\enspace
Jialin Wang was supported by the Jiangxi Provincial Natural Science
Foundation (Grant No.~20242BAB26003). Shuijin Zhang was supported by
the Science and Technology Research Project of Jiangxi Provincial
Department of Education (Grant No.~GJJ2401103) and the Special Project
for the Training of Early-Career Young Scientific and Technological
Talents in Jiangxi Province (Grant No.~20252BEJ730255).

\smallskip
\noindent\textbf{Author Contribution}\enspace
Both authors contributed equally to the mathematical analysis,
calculations, and preparation of the manuscript.

\smallskip
\noindent\textbf{Conflict of Interest}\enspace
The authors declare that they have no conflict of interest between
each other.

\smallskip
\noindent\textbf{Data Availability Statement}\enspace
All of the data for the research is included in the manuscript.

\smallskip
\noindent\textbf{Declaration of AI Use}\enspace
Through joint discussions, the authors developed the research ideas,
the proof strategy, and the overall framework of this study.
The authors used artificial intelligence (AI) to assist in deriving
some of the formulas. They take full responsibility for the entire
content of the manuscript.

\raggedbottom

\end{document}